\RequirePackage[dvipsnames]{xcolor}
\documentclass[journal,twoside,web]{ieeecolor}
\usepackage{generic}

\usepackage{amsmath,amssymb,amsfonts}

\usepackage{amsthm}

\newtheoremstyle{ieeeconf}
  {0pt}   
  {0pt}   
  {\normalfont}  
  {\parindent}       
  {\itshape} 
  {:}         
  { } 
  {\thmname{#1} \thmnumber{#2}\thmnote{ (#3)}} 
\makeatletter
\renewenvironment{proof}[1][\proofname]{\par
  \pushQED{\qed}%
  \normalfont \topsep\z@
  \trivlist
  \item[\hskip2em
        \itshape
    #1\@addpunct{:}]\ignorespaces
}{%
  \popQED\endtrivlist\@endpefalse
}
\makeatother

\usepackage{mathtools}
\usepackage{bm}
\usepackage{graphicx}
\usepackage{booktabs}
\usepackage{multirow}
\usepackage{array}
\usepackage{cite}
\usepackage{tikz}
\usepackage{pgfplots}
\pgfplotsset{compat=1.18}
\usepgflibrary{arrows.meta}
\usetikzlibrary{
    arrows.meta, positioning, backgrounds, shapes, angles,
    fit, hobby, decorations.markings, decorations.pathreplacing,
    3d, calc, quotes, shadows
}
\pgfdeclarelayer{background}
\pgfsetlayers{background,main}
\usepgfplotslibrary{fillbetween}

\let\labelindent\relax
\usepackage{enumitem}
\usepackage{dsfont}
\usepackage{wrapfig}
\usepackage{subcaption}
\usepackage{nicematrix}
\makeatletter
\let\NAT@parse\undefined
\makeatother
\usepackage[hidelinks]{hyperref}

\definecolor{myblue}{HTML}{006AA3}
\definecolor{mygreen}{HTML}{5B9A64}
\definecolor{myred}{HTML}{C1121F}
\definecolor{myorange}{HTML}{FAA00F}
\definecolor{mypurple}{HTML}{6D4C94}

\newcommand{\R}{\mathbb{R}}

\newcommand{\Fcal}{\mathcal{F}}

\newcommand{\Lcal}{\mathcal{L}}
\newcommand{\Mcal}{\mathcal{M}}

\newcommand{\Scal}{\mathcal{S}}

\newcommand{\Vcal}{\mathcal{V}}

\newtheorem{theorem}{Theorem}
\newtheorem{definition}{Definition}
\newtheorem{proposition}{Proposition}

\newtheorem{lemma}{Lemma}
\newtheorem{corollary}{Corollary}

\newtheorem{remark}{Remark}

\usepackage{expl3}

\ExplSyntaxOff

\tikzset{
    node style/.style={circle, draw, fill=white, inner sep=1pt, minimum size=1.5em},
    main line/.style={thick}
}

\newcommand{\Sym}{\mathbb{S}}
\newcommand{\tr}{\operatorname{tr}}
\newcommand{\rk}{\operatorname{rank}}

\newcommand{\diag}{\operatorname{diag}}

\begin{document}

\title{Performance Estimation Reveals Worst-Case Limitations of Finite-Horizon LQR}

\author{Anthony Couthures, Gianluca Bianchin, and Julien M. Hendrickx 
    \thanks{
        The authors are with the ICTEAM Institute, UCLouvain, Belgium. G. Bianchin is also an Investigator of the WEL Research Institute, Belgium.
        This research is supported in part by the ``SIDDARTA'' Concerted Research Action (ARC) granted by UCLouvain and in part by the ``InterpoControl'' F.R.S.-FNRS research project (PDR). Generative AI tools (Gemini 3.1, Claude Opus 5.5) were used to improve the code used in the numerical investigations. Corresponding author: {\tt\small anthony.couthures@uclouvain.be}}%
}

\maketitle

\begin{abstract}
    Linear quadratic regulation (LQR) is a cornerstone of control theory, yet exact worst-case estimates of its performance over classes of plants and design weights have remained elusive. In this work, we develop a performance estimation framework to compute exact worst-case bounds for finite-horizon LQR over such classes. By combining the Performance Estimation Problem (PEP) framework with linear operator interpolation, we reformulate these problems as convex, dimension-free semidefinite programs. Our framework computes worst-case performance bounds along with system instances that achieve them; it also allows us to quantify how optimal trajectories change when the weights or prediction horizon is varied on the same plant. We apply the framework to study four properties of LQR: state amplification, actuator ringing, sensitivity to state-weight tuning, and sensitivity to the prediction horizon. For each problem, a semidefinite program provides exact numerical bounds, and the reconstructed systems guide the derivation of analytical bounds. Interestingly, results show that LQR control design can amplify the state even on a contractive plant, and that increasing state penalties can increase cumulative state energy, hence revealing several worst-case limitations of LQR design.
\end{abstract}

\section{Introduction}\label{sec:introduction}

The finite-horizon Linear Quadratic Regulator (LQR) is one of the most widely used tools in optimal control~\cite{anderson1990optimal, bertsekas2017dynamic}. It is used both on its own for finite-time maneuvers and tracking, and as the unconstrained core of linear Model Predictive Control (MPC)~\cite{mayne2000constrained, rawlings2017model}. For any linear system $x_{t+1} = Ax_{t} + Bu_{t}$ and positive semi-definite weights $Q, S \succeq 0$, $R \succ 0$, minimizing a quadratic sum over a horizon $N$ gives a unique linear state-feedback law that is easy to compute via the backward Riccati recursion.

In practice, the LQR cost is only one measure of closed-loop behavior. Large transient state peaks may violate safety limits~\cite{sussmann1991peaking, whidborne2007minimization, polyak2016large}, while rapid input oscillations can wear out actuators or excite unmodeled high-frequency modes~\cite{zafiriou1985digital, durand2016economic}. Designers must also choose weights and a prediction horizon: weights express a trade-off between state regulation and control effort~\cite{bryson1975applied, alhajeri2020tuning, marco2016automatic}, whereas shorter horizons reduce the computational burden of receding-horizon control~\cite{wang2010fast}. Understanding the consequences of these choices is important for achieving the desired closed-loop behavior~\cite{grune2008infinite, zhang2023revisiting}.

A natural question is therefore whether we can compute exact worst-case bounds on such quadratic trajectory quantities over an entire class of unknown plants $(A, B)$ and weights $(Q, R, S)$, and identify the worst-case systems $(A^*, B^*)$. Rather than testing one fixed plant at a time, we study classes defined by spectral-norm and symmetric eigenvalue bounds, without fixing the state or input dimensions. This yields bounds valid in any dimension and reveals which plant structures cause poor transient behavior.

Answering this over a finite horizon is much harder than in the infinite-horizon case, where the feedback gain is constant and can be studied via eigenvalues, Lyapunov equations, or cheap-control limits~\cite{francis1978bounded, whidborne2007minimization}. Over a finite horizon $N$, the optimal gains $K_{t}$ vary with time and depend on the terminal boundary, where infinite-horizon Riccati intuition can fail~\cite{bitmead1985monotonicity}. Optimizing directly over a class of matrices $(A, B, Q, R, S)$ via the backward Riccati recursion involves $N$ nested inversions $(R + B^\top P_{t+1} B)^{-1}$, resulting in a high-degree nonconvex rational problem. Scalar examples ($n = 1$) also mislead: for any scalar contractive plant ($|a| \le L_A \le 1$), LQR never exceeds open-loop decay and increasing the state weights never increases cumulative state energy, whereas both properties fail in higher dimensions.

In this paper, we address these difficulties by bringing the Performance Estimation Problem (PEP) framework~\cite{drori2014performance, taylor2017smooth} from optimization into finite-horizon optimal control via a four-step pipeline (Fig.~\ref{fig:pep_pipeline}). First, we replace the backward Riccati recursion with the linear two-point Karush-Kuhn-Tucker (KKT) conditions, removing all matrix inversions. Second, we replace the unknown matrices by necessary and sufficient linear operator interpolation conditions~\cite{bousselmi2024interpolation} and lift the trajectory vectors into Gram matrices. Theorem~\ref{thm:exact_sdp} proves that this nonconvex, dimension-free problem is equivalent to a single convex Semidefinite Program (SDP) that optimizes jointly over the plant class, penalty weights, and optimal controller, and directly couples trajectories on the same plant. Third (Stage~1), solving this SDP at a fixed horizon returns the exact worst-case bound over all dimensions and a low-dimensional worst-case plant. Fourth (Stage~2), inspecting these reconstructed plants guides tight analytical proofs valid for all horizons and dimensions.

\subsection{Related Work}
The PEP framework was originally introduced to compute exact worst-case convergence bounds for first-order optimization algorithms via convex SDPs~\cite{drori2014performance, taylor2017smooth}. In optimization, these numerical SDPs have guided closed-form bounds and counterexamples~\cite{kim2016optimized, goujaud2025provable, grimmer2024provably}, and have been extended to decentralized methods~\cite{colla2023automatic}. In this sense, our work reverses the transfer in~\cite{lessard2016analysis}, which brought control-theoretic Integral quadratic constraints into optimization: here we bring PEP from optimization into control. Our formulation relies on linear operator interpolation~\cite{bousselmi2024interpolation}, which characterizes vector sequences generated by norm-bounded or symmetric eigenvalue-bounded matrices through quadratic inequalities.

In control, operator interpolation was recently used for data-driven one-step prediction of noisy linear systems with an unknown norm-bounded matrix $A$~\cite{vanelli2026interpolation}. For finite-horizon LQR, PEP was also applied to study norm-bounded perturbations $(\Delta_A, \Delta_B)$ around a fixed nominal plant $(A_0, B_0)$ and fixed feedback gains~\cite{couthures2026worst}; however, fixing the nominal plant and dimension introduces nonconvex rank constraints and yields an SDP relaxation. Outside PEP, related works design min--max robust infinite-horizon LQR controllers~\cite{jongeneel2019robust} or derive Riccati-based receding-horizon suboptimality bounds~\cite{shi2026suboptimality}. To our knowledge, no prior exact, dimension-free convex formulation optimizes jointly over the unknown plant $(A, B)$, weights $(Q, R, S)$, and optimal finite-horizon LQR controller.

\subsection{Notation}
Let $\mathbb{R}^n$ denote the $n$-dimensional Euclidean space with inner product $x^\top y$ and Euclidean norm $\|x\| = \sqrt{x^\top x}$. For a matrix $M \in \mathbb{R}^{p\times q}$, $\|M\|_2 = \sigma_{\max}(M)$ denotes its spectral (operator) norm, and $\|M\|_F = \sqrt{\operatorname{tr}(M^\top M)}$ its Frobenius norm. Let $\mathbb{S}^n$ denote the space of $n \times n$ real symmetric matrices; $M \succeq 0$ ($M \succ 0$) indicates that $M \in \mathbb{S}^n$ is positive semidefinite (positive definite), with $\mathbb{S}_+^n$ ($\mathbb{S}_{++}^n$) denoting the corresponding cones (we drop the superscript $n$ and write $\mathbb{S}_+$ and $\mathbb{S}_{++}$ when the dimension is free), and $M \preceq M'$ (the Loewner order) means $M' - M \succeq 0$. The canonical basis vectors of $\mathbb{R}^n$ are denoted by $e_1, \dots, e_n$. The concatenation of a sequence of vectors $\{v_i\}_{i=0}^{K-1} \subset \mathbb{R}^d$ is denoted in boldface by $\bm{v} = [v_0, \dots, v_{K-1}] \in \mathbb{R}^{d\times K}$, with Gram matrix $G = \bm{v}^\top \bm{v} \in \mathbb{S}_+^K$ whose $(i,j)$ entry is $v_i^\top v_j$. Non-bold capitals (e.g., $A, B, Q$) denote linear operators. A matrix class or worst-case problem is \emph{dimension-free} when the state and input dimensions $n, m \ge 1$ are not fixed a priori. A symmetric weight matrix is \emph{isotropic} if $M = \alpha I_d$ for some scalar $\alpha \in \R$ (scaling all directions equally), and \emph{anisotropic} if it has unequal eigenvalues. Throughout, norm bounds such as $\|A\|_2 \le L_A$ with $Q = I_n$ refer to the chosen state coordinates.

\section{Finite-Horizon LQR and Problem Formulation}
\label{sec:lqr_formulation}

\begin{table*}[t]
    \centering
    \caption{Summary of the four finite-horizon LQR problems in Sections~\ref{sec:single_traj}--\ref{sec:comparative} ($\Delta u_{t} := u_{t+1} - u_{t}$). Throughout, $\|A\|_2 \le L_A$, default weights are $Q = S = I_n$ and $R = I_m$ (general isotropic weights follow from Remark~\ref{rem:weight_scaling}), and $\|x_0\|^2 \le 1$ (except in Section~\ref{subsec:app_tuning_paradox}, where $\sum_{t=1}^N \|x_{t}^{(I)}\|^2 \le 1$).}
    \label{tab:pep_metrics}
    \renewcommand{\arraystretch}{1.2}
    \footnotesize
    \begin{tabular*}{\textwidth}{@{\extracolsep{\fill}}llllll@{}}
        \toprule
        \textbf{Sec.}                   & \textbf{Problem}     & \textbf{Criterion}                                         & \textbf{Constraints}                                      & \textbf{Trajectories} & \textbf{Analytical Follow-Up}                               \\
        \midrule
        \ref{subsec:app_inflation}      & State amplification \hyperref[P1]{(P1)}  & $\|x_1\|^2/\|x_0\|^2$                               & $\|B\|_2 \le L_B$                                  & Single                & Exact closed form (Thm.~\ref{thm:first_step_amplification}) \\
        \ref{subsec:app_ringing}        & Actuator ringing \hyperref[P2]{(P2)}     & $\sum_{t=0}^{N-2} \|\Delta u_{t}\|^2$        & $\|B\|_2 \le L_B$                                         & Single                & --- (numerical SDP only)                                    \\
        \ref{subsec:app_tuning_paradox} & Anisotropic tuning \hyperref[P3]{(P3)}   & $\sum_{t=1}^N \big(\|x_{t}^{(Q)}\|^2 - \|x_{t}^{(I)}\|^2\big)$ & $\|B\|_2 \le L_B,\; \mu_Q I_n \preceq Q, S \preceq L_Q I_n$ & $2$ coupled           & Analytical bounds (Prop.~\ref{prop:aniso_bound})            \\
        \ref{subsec:app_horizon}        & Horizon sensitivity \hyperref[P4]{(P4)}  & $\|u_0^{(N)} - u_0^{(M)}\|^2/\|x_0\|^2$             & $\|B\|_2 \le L_B$                                         & $2$ coupled           & Exact closed form (Thm.~\ref{thm:horizon})                  \\
        \bottomrule
    \end{tabular*}
\end{table*}

Consider a discrete-time linear system $x_{t+1} = A x_{t} + B u_{t}$ with state trajectory $\{x_{t}\}_{t=0}^N \subset \R^n$ and control sequence $\{u_{t}\}_{t=0}^{N-1} \subset \R^m$, where $A \in \R^{n \times n}$ and $B \in \R^{n \times m}$ are the state transition and input matrices. Over a finite horizon $N$, the Linear Quadratic Regulator (LQR) seeks a control sequence that minimizes a cumulative quadratic cost balancing state regulation and control effort:
\begin{align}
    J^*(x_0)            & = \min_{\substack{u_0, \dots, u_{N-1} \\ x_1, \dots, x_N}} \quad  x_N^\top S x_N + \sum_{t=0}^{N-1} \left( x_{t}^\top Q x_{t} + u_{t}^\top R u_{t} \right) \nonumber \\
    \textrm{s.t.} \quad & x_{t+1} = A x_{t} + B u_{t}, \quad \forall t \in \{0, \dots, N-1\},   \label{eq:lqr_primal}                                                                          \\
                        & x_0 \text{ given}, \nonumber
\end{align}
where $Q \in \Sym^n_+$ and $S \in \Sym^n_+$ are the stage and terminal state penalty matrices, and $R \in \Sym^m_{++}$ ($R \succ 0$) is the control penalty matrix.

We develop a general method to compute tight worst-case bounds on a quadratic quantity $\Phi$ evaluated on the optimal LQR trajectory (such as a transient state norm or input variation), along with an attaining realization $\Mcal^* := (A^*, B^*, Q^*, R^*, S^*)$ and initial state $x_0^*$. The bounds hold over a dimension-free matrix class $\Mcal := (A, B, Q, R, S) \in \Fcal := \Fcal_A \times \Fcal_B \times \Fcal_Q \times \Fcal_R \times \Fcal_S$, typically spectral-norm bounded sets for $\Fcal_A, \Fcal_B$ and symmetric eigenvalue-bounded sets ($\mu I_d \preceq M \preceq L I_d$) for $\Fcal_Q, \Fcal_S \subset \Sym_+$, $\Fcal_R \subset \Sym_{++}$ (covering fixed isotropic weights when lower and upper bounds coincide), though any class admitting quadratic interpolation conditions applies.

Given a quadratic criterion $\Phi: \R^{n \times (N+1)} \times \R^{m \times N} \to \R$ that depends only on inner products among state-space vectors and among input-space vectors, with no cross terms between $\R^n$ and $\R^m$, we consider the worst-case problem:
\begin{align}
                        & \rho^* := \sup_{\substack{n, m \ge 1,\; \Mcal \in \Fcal \\ x_0, \, \{x_{t}\}_{t=1}^N, \, \{u_{t}\}_{t=0}^{N-1}}} \quad  \Phi\big(\{x_{t}\}_{t=0}^N, \{u_{t}\}_{t=0}^{N-1}\big) \nonumber \\
    \textrm{s.t.} \quad & \|x_0\|^2 \le 1, \label{eq:abstract_wc_lqr}                                                                                                                                              \\
                        & \big(\{x_{t}\}_{t=1}^N, \{u_{t}\}_{t=0}^{N-1}\big) \text{ solves \eqref{eq:lqr_primal}}. \nonumber
\end{align}
Problem~\eqref{eq:abstract_wc_lqr} simultaneously searches over all dimensions $(n, m)$, all admissible plants $(A, B)$ and LQR weights $(Q, R, S)$ in $\Fcal$, and all initial states $x_0$ in the unit ball to find the largest possible value of $\Phi$ along the resulting optimal LQR trajectory.

By choosing criteria $\Phi$ in~\eqref{eq:abstract_wc_lqr} that differ from the LQR cost, we obtain the following worst-case analysis problems:

\begin{itemize}
    \item[(P1)] \label{P1}\textit{First-step state amplification.} The LQR objective in \eqref{eq:lqr_primal} does not directly constrain the state magnitude at a particular time. Choosing $\Phi=\|x_1\|^2$ and restricting the plant class to $\|A\|_2\le L_A\le 1$ yields the largest first-step state energy over contractive plants and initial states in the unit ball. By homogeneity, this also gives the worst-case amplification $\|x_1\|^2/\|x_0\|^2$ for nonzero initial states.

    \item[(P2)] \label{P2}\textit{Actuator ringing.} The LQR formulation \eqref{eq:lqr_primal} penalizes the input magnitude but not changes between successive inputs. Choosing $\Phi=\sum_{t=0}^{N-2}\|u_{t+1}-u_t\|^2$ yields the largest cumulative input variation over the plant class. Varying the bound $L_B$ on $\|B\|_2$ then shows how this worst case depends on the admissible input matrices.
\end{itemize}

By default, problem~\eqref{eq:abstract_wc_lqr} evaluates one optimal LQR trajectory at a time. In practice, designers may also want to understand how the controller's behavior changes when they adjust its weights or prediction horizon. To study these effects, we extend the formulation to compare two optimal trajectories on the same plant and from the same initial state. We then search over the plant class for the largest difference between the two trajectories. This leads to the following problems:

\begin{itemize}
    \item[(P3)] \label{P3}\textit{State-weight tuning.} Increasing state penalties is intended to improve regulation, but may increase cumulative Euclidean state energy. We quantify the worst-case relative increase $\Phi = (\sum_{t=1}^N (\|x_t^{(Q)}\|^2-\|x_t^{(I)}\|^2)) / (\sum_{t=1}^N \|x_t^{(I)}\|^2)$, where $x_t^{(I)}$ and $x_t^{(Q)}$ are the states obtained with baseline state weights $Q=S=I_n$ and increased state weights, respectively.

    \item[(P4)] \label{P4} \textit{Horizon sensitivity.}
          In receding-horizon control, the prediction horizon affects the applied control action. We quantify the worst-case squared difference between the first inputs for horizons $N$ and $M>N$, using the criterion $\|u_0^{(N)}-u_0^{(M)}\|^2$.
\end{itemize}

We study the single-trajectory instances \hyperref[P1]{(P1)} and \hyperref[P2]{(P2)} in Section~\ref{sec:single_traj}. The coupled-trajectory extension used for \hyperref[P3]{(P3)} and \hyperref[P4]{(P4)} is developed in Section~\ref{sec:pep_framework} and applied in Section~\ref{sec:comparative}. In all four instances, the plant class satisfies $\|A\|_2\le L_A$ and $\|B\|_2\le L_B$. Table~\ref{tab:pep_metrics} summarizes the settings.

Solving~\eqref{eq:abstract_wc_lqr} and its coupled-trajectory extension via standard LQR tools is difficult because optimal trajectories are classically characterized through the backward Riccati recursion:
\begin{equation}
    \label{eq:riccati_recursion}
    P_{t} = Q + A^\top P_{t+1} A - A^\top P_{t+1} B (R + B^\top P_{t+1} B)^{-1} B^\top P_{t+1} A,
\end{equation}
with $P_N = S$ and optimal feedback gains $K_{t} = -(R + B^\top P_{t+1} B)^{-1} B^\top P_{t+1} A$. When $(A, B, Q, R, S)$ are fixed, \eqref{eq:riccati_recursion} is easily computed backward in time. However, when these matrices are decision variables in~\eqref{eq:abstract_wc_lqr}, the matrix inversion $(R + B^\top P_{t+1} B)^{-1}$ is calculated at every time step, making the closed-loop trajectory a high-degree rational function of the unknown matrices.

\section{The Performance Estimation Problem Reformulation}
\label{sec:pep_framework}

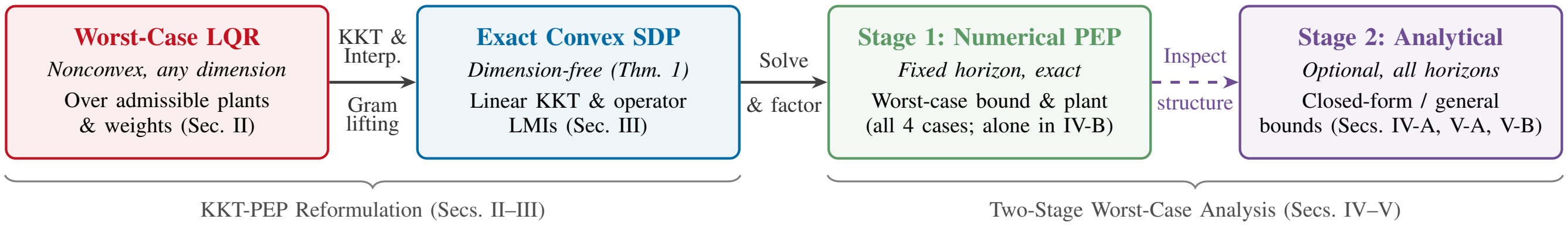
\begin{figure*}[t]
    \centering
    \begin{tikzpicture}[
            box/.style={
                    rectangle, rounded corners=3pt, draw=#1, fill=#1!7,
                    line width=0.8pt, align=center,
                    text width=3.35cm, inner sep=4pt, minimum height=1.72cm,
                    font=\footnotesize
                },
            arr/.style={-{Stealth[length=5pt,width=4pt]}, line width=0.9pt, draw=black!75},
            darr/.style={-{Stealth[length=5pt,width=4pt]}, line width=0.9pt, dashed, draw=mypurple},
            lbl/.style={font=\scriptsize, align=center, text=black!80}
        ]
        \node[box=myred] (prob) {
            \textbf{\textcolor{myred}{Worst-Case LQR}}\\[1pt]
            \textit{\scriptsize Nonconvex, any dimension}\\[2pt]
            {\scriptsize Over admissible plants\\[-1pt]\& weights (Sec.~\ref{sec:lqr_formulation})}
        };

        \node[box=myblue, right=0.98cm of prob] (sdp) {
            \textbf{\textcolor{myblue}{Exact Convex SDP}}\\[1pt]
            \textit{\scriptsize Dimension-free (Thm.~\ref{thm:exact_sdp})}\\[2pt]
            {\scriptsize Linear KKT \& operator\\[-1pt]LMIs (Sec.~\ref{sec:pep_framework})}
        };

        \node[box=mygreen, right=0.98cm of sdp] (stage1) {
            \textbf{\textcolor{mygreen}{Stage 1: Numerical PEP}}\\[1pt]
            \textit{\scriptsize Fixed horizon, exact}\\[2pt]
            {\scriptsize Worst-case bound \& plant\\[-1pt](all 4 cases; alone in~\ref{subsec:app_ringing})}
        };

        \node[box=mypurple, right=0.98cm of stage1] (stage2) {
            \textbf{\textcolor{mypurple}{Stage 2: Analytical}}\\[1pt]
            \textit{\scriptsize Optional, all horizons}\\[2pt]
            {\scriptsize Closed-form / general\\[-1pt]bounds (Secs.~\ref{subsec:app_inflation}, \ref{subsec:app_tuning_paradox}, \ref{subsec:app_horizon})}
        };

        \draw[arr] (prob) -- node[above=1pt, lbl]{KKT \&\\[-2pt]Interp.} node[below=1pt, lbl]{Gram\\[-2pt]lifting} (sdp);
        \draw[arr] (sdp) -- node[above=1pt, lbl]{Solve} node[below=1pt, lbl]{\& factor} (stage1);
        \draw[darr] (stage1) -- node[above=1pt, lbl, text=mypurple]{Inspect} node[below=1pt, lbl, text=mypurple]{structure} (stage2);

        \draw[decorate, decoration={brace, amplitude=4pt, mirror}, draw=black!50, line width=0.6pt]
        ([yshift=-5pt]prob.south west) -- ([yshift=-5pt]sdp.south east)
            node[midway, below=5pt, font=\scriptsize, text=black!70]{KKT-PEP Reformulation (Secs.~\ref{sec:lqr_formulation}--\ref{sec:pep_framework})};
        \draw[decorate, decoration={brace, amplitude=4pt, mirror}, draw=black!50, line width=0.6pt]
        ([yshift=-5pt]stage1.south west) -- ([yshift=-5pt]stage2.south east)
            node[midway, below=5pt, font=\scriptsize, text=black!70]{Two-Stage Worst-Case Analysis (Secs.~\ref{sec:single_traj}--\ref{sec:comparative})};
    \end{tikzpicture}
    \caption{Overview of the KKT-PEP method (Theorem~\ref{thm:exact_sdp}) and two-stage workflow. The worst-case LQR problem becomes an exact convex SDP, which Stage~1 solves for numerical bounds and worst-case plants to guide analytical proofs in Stage~2.}
    \label{fig:pep_pipeline}
\end{figure*}

Using the PEP framework~\cite{drori2014performance,taylor2017smooth,bousselmi2024interpolation} (left half of Fig.~\ref{fig:pep_pipeline}), we bypass the Riccati nonlinearity~\eqref{eq:riccati_recursion} and reformulate~\eqref{eq:abstract_wc_lqr} into an exact convex SDP~\cite{vandenberghe1996semidefinite} in four steps: rewriting LQR optimality through its linear KKT conditions (Section~\ref{subsec:kkt_lqr}), abstracting the problem over vector sequences (Section~\ref{subsec:sequence_abstraction}), enforcing operator existence via interpolation conditions (Section~\ref{subsec:interpolation}), and lifting into Gram matrices (Section~\ref{subsec:gram_sdp}).

\subsection{KKT Formulation of Finite-Horizon LQR}
\label{subsec:kkt_lqr}

To avoid the nonlinearity of the Riccati recursion~\eqref{eq:riccati_recursion}, we characterize the optimal LQR trajectory in~\eqref{eq:lqr_primal} through its Karush-Kuhn-Tucker (KKT) optimality conditions~\cite{anderson1990optimal, bertsekas2017dynamic}. Since $Q \succeq 0$, $S \succeq 0$, and $R \succ 0$, problem~\eqref{eq:lqr_primal} is strictly convex in the control inputs $\{u_{t}\}_{t=0}^{N-1}$ with linear equality constraints. Therefore, a trajectory $(\{x_{t}\}_{t=1}^N, \{u_{t}\}_{t=0}^{N-1})$ is uniquely optimal for~\eqref{eq:lqr_primal} if and only if there exist co-state vectors (known as the Lagrange multipliers) $p_1, \dots, p_N \in \R^n$ satisfying the two-point boundary-value KKT system for $t \in \{0, \dots, N-1\}$:
\begin{subequations}
    \label{eq:kkt_system}
    \begin{align}
        x_{t+1} & = A x_{t} + B u_{t},          \label{eq:kkt_primal}     \\
        0       & = R u_{t} + B^\top p_{t+1}, \label{eq:kkt_stationarity} \\
        p_{t}   & = Q x_{t} + A^\top p_{t+1}, \label{eq:kkt_dual}         \\
        p_N     & = S x_N,                  \label{eq:kkt_terminal}
    \end{align}
\end{subequations}
where evaluating~\eqref{eq:kkt_dual} at $t = 0$ defines the initial co-state $p_0 := Q x_0 + A^\top p_1 = \frac{1}{2} \nabla_{x_0} J^*(x_0)$ (so that $J^*(x_0)=x_0^\top p_0$). The criterion $\Phi$ in~\eqref{eq:abstract_wc_lqr} may also include inner products involving these co-states and operator outputs.

Replacing the optimality condition in~\eqref{eq:abstract_wc_lqr} with~\eqref{eq:kkt_system} removes all Riccati inversions, leaving only bilinear matrix-vector products ($A x_{t}, B u_{t}, A^\top p_{t+1}, B^\top p_{t+1}, Q x_{t}, R u_{t}, S x_N$).

\subsection{The Abstract Sequence Formulation}
\label{subsec:sequence_abstraction}

When replacing the optimality condition in~\eqref{eq:abstract_wc_lqr} with the KKT system~\eqref{eq:kkt_system}, the products $A x_{t}$, $B u_{t}$, $A^\top p_{t+1}$, $B^\top p_{t+1}$, $Q x_{t}$, $R u_{t}$, and $S x_N$ make the constraints bilinear in the matrices and trajectory vectors. To decouple these bilinearities, the key idea is to introduce independent vector variables for each matrix-vector product, together with constraints ensuring that they indeed arise from matrices in the allowed classes $\Fcal$. For each step $t \in \{0, \dots, N-1\}$, we define:
\begin{equation}
    \label{eq:lifted_vars}
    \begin{aligned}
        y_{A,t} & = A x_{t} \in \R^n, & q_{A,t} & = A^\top p_{t+1} \in \R^n, \\
        y_{B,t} & = B u_{t} \in \R^n, & q_{B,t} & = B^\top p_{t+1} \in \R^m, \\
        y_{Q,t} & = Q x_{t} \in \R^n, & y_{R,t} & = R u_{t} \in \R^m,
    \end{aligned}
\end{equation}
along with the terminal vector $y_S = S x_N \in \R^n$. To write the sequence relations compactly, we stack the vectors over $t \in \{0, \dots, N-1\}$ into the data matrices
\begin{equation*}
    \begin{aligned}
        \bm{x}, \bm{y}_A, \bm{q}_A, \bm{y}_B, \bm{y}_Q & \in \R^{n \times N}, & \bm{u}, \bm{q}_B, \bm{y}_R & \in \R^{m \times N},
    \end{aligned}
\end{equation*}
where each matrix takes the form $\bm{v} = [v_0, \dots, v_{N-1}]$, and we similarly stack the co-states as $\bm{p} = [p_1, \dots, p_N] \in \R^{n \times N}$.

Substituting~\eqref{eq:lifted_vars} into the KKT system~\eqref{eq:kkt_system} turns the optimality conditions into linear equations between the vector sequences for all $t \in \{0, \dots, N-1\}$, independent of the explicit matrices $(A, B, Q, R, S)$:
\begin{subequations}
    \label{eq:kkt_lifted_linear}
    \begin{align}
        x_{t+1} - y_{A,t} - y_{B,t} & = 0, \label{eq:kkt_lin_x} \\
        p_{t} - y_{Q,t} - q_{A,t}   & = 0, \label{eq:kkt_lin_p} \\
        y_{R,t} + q_{B,t}           & = 0, \label{eq:kkt_lin_u} \\
        p_N - y_S                   & = 0. \label{eq:kkt_lin_N}
    \end{align}
\end{subequations}
Instead of optimizing directly over the matrices $(A, B, Q, R, S)$, our decision variables are now collected into the state-space and input-space sequence matrices
\begin{equation}
    \label{eq:psi_matrices}
    \begin{aligned}
        \Psi_{\mathrm{x}} & := \big[\, \bm{x}, \; x_N, \; p_0, \; \bm{p}, \; \bm{y}_A, \; \bm{y}_B, \; \bm{q}_A, \; \bm{y}_Q, \; y_S \,\big] \in \R^{n \times d_{\mathrm{x}}}, \\
        \Psi_{\mathrm{u}} & := \big[\, \bm{u}, \; \bm{q}_B, \; \bm{y}_R \,\big] \in \R^{m \times d_{\mathrm{u}}},
    \end{aligned}
\end{equation}
where $d_{\mathrm{x}}$ and $d_{\mathrm{u}}$ denote the total numbers of columns, constrained by the linear KKT equations~\eqref{eq:kkt_lifted_linear} and by the existence of matrices in $\Fcal$ matching all forward and adjoint outputs in~\eqref{eq:lifted_vars}. With a slight abuse of notation, we write $\Phi(\bm{x}, x_N, \bm{u})$ for the criterion evaluated on these stacked sequences. Problem~\eqref{eq:abstract_wc_lqr} can thus be rewritten as the sequence optimization problem:
\begin{align}
                        & \rho^* = \sup_{n, m \ge 1,\; \Psi_{\mathrm{x}},\, \Psi_{\mathrm{u}}} \quad \Phi(\bm{x}, x_N, \bm{u}) \nonumber            \\
    \textrm{s.t.} \quad & \|x_0\|^2 \le 1, \quad \text{\eqref{eq:kkt_lin_x}--\eqref{eq:kkt_lin_N}}, \label{eq:abstract_seq_pep}                     \\
                        & \exists A \in \Fcal_A \text{ s.t. } \bm{y}_A = A \bm{x} \text{ and } \bm{q}_A = A^\top \bm{p}, \nonumber                  \\
                        & \exists B \in \Fcal_B \text{ s.t. } \bm{y}_B = B \bm{u} \text{ and } \bm{q}_B = B^\top \bm{p}, \nonumber                  \\
                        & \exists Q \in \Fcal_Q \text{ s.t. } \bm{y}_Q = Q \bm{x}, \quad \exists S \in \Fcal_S \text{ s.t. } y_S = S x_N, \nonumber \\
                        & \exists R \in \Fcal_R \text{ s.t. } \bm{y}_R = R \bm{u}. \nonumber
\end{align}
In~\eqref{eq:abstract_seq_pep}, the optimality of the control law is encoded directly in the linear constraints~\eqref{eq:kkt_lin_x}--\eqref{eq:kkt_lin_N} through the KKT conditions.

\begin{remark}[Isotropic Penalty Matrices]
    \label{rem:isotropic_qrs}
    When a penalty matrix is fixed to a scaled identity, such as $Q = L_Q I_n$, $R = L_R I_m$, or $S = L_S I_n$, the corresponding sequence variable is no longer needed: one directly substitutes $y_{Q,t} = L_Q x_{t}$, $y_{R,t} = L_R u_{t}$, or $y_S = L_S x_N$ into~\eqref{eq:kkt_lifted_linear} and drops the associated existence constraint in~\eqref{eq:abstract_seq_pep}.
\end{remark}

\subsection{Operator Interpolation: Enforcing Matrix Existence}
\label{subsec:interpolation}

The last five constraints in~\eqref{eq:abstract_seq_pep} require the existence of matrices $A \in \Fcal_A$, $B \in \Fcal_B$, $Q \in \Fcal_Q$, $R \in \Fcal_R$, and $S \in \Fcal_S$ consistent with the forward and adjoint (transpose) sequence evaluations for the matrices $A$ and $B$. To translate these existence constraints into algebraic inequalities that can be encoded in a solver, we build upon the linear operator interpolation conditions established in~\cite{bousselmi2024interpolation}.

\begin{definition}[$\Fcal$-Interpolability~\cite{bousselmi2024interpolation}]
    \label{def:interpolability}
    Let $\Fcal \subset \R^{d_2 \times d_1}$ be a class of linear operators. Two pairs of data matrices $(\bm{x}, \bm{y}) \in \R^{d_1 \times N_1} \times \R^{d_2 \times N_1}$ and $(\bm{p}, \bm{q}) \in \R^{d_2 \times N_2} \times \R^{d_1 \times N_2}$ are said to be \emph{$\Fcal$-interpolable} if there exists a matrix $M \in \Fcal$ such that $\bm{y} = M \bm{x}$ and $\bm{q} = M^\top \bm{p}$.
\end{definition}

In robust control, system matrices and uncertainties are typically characterized by norm bounds, eigenvalue bounds, or symmetry properties. For general rectangular operators ($d_1, d_2$ arbitrary), we consider the standard class of spectral-norm bounded operators:
\[
    \Lcal_L := \big\{ M \in \R^{d_2 \times d_1} \;\big|\; \|M\|_2 \le L \big\}, \quad L \ge 0.
\]

For square symmetric operators ($d_1 = d_2 = d$), we consider the class of symmetric operators with eigenvalues in $[\mu, L]$:
\[
    \Scal_{\mu,L} := \big\{ M \in \Sym^d \;\big|\; \mu I_d \preceq M \preceq L I_d \big\}, \quad \mu \le L,
\]
which recovers the fixed isotropic weight $M = L I_d$ when the lower and upper bounds coincide ($\mu = L$). The necessary and sufficient interpolation conditions for $\Lcal_L$ and $\Scal_{\mu,L}$ are established in~\cite{bousselmi2024interpolation} and summarized below.

\begin{lemma}[$\Lcal_L$ and $\Scal_{\mu,L}$-Interpolation Conditions~\cite{bousselmi2024interpolation}]
    \label{lem:interp_sector}
    Let $(\bm{x}, \bm{y}) \in \R^{d_1 \times N_1} \times \R^{d_2 \times N_1}$ and $(\bm{p}, \bm{q}) \in \R^{d_2 \times N_2} \times \R^{d_1 \times N_2}$ be data matrices.
    \begin{enumerate}[wide]
        \item \textbf{Class $\Lcal_L$ ($d_1, d_2$ arbitrary):} $(\bm{x}, \bm{y})$ and $(\bm{p}, \bm{q})$ are $\Lcal_L$-interpolable if and only if:
              \begin{subequations}
                  \label{eq:interp_L}
                  \begin{align}
                      \bm{x}^\top \bm{q}  - \bm{y}^\top \bm{p}    & = 0, \label{eq:interp_L_adj}          \\
                      L^2 \bm{x}^\top \bm{x} - \bm{y}^\top \bm{y} & \succeq 0, \label{eq:interp_L_primal} \\
                      L^2 \bm{p}^\top \bm{p} - \bm{q}^\top \bm{q} & \succeq 0. \label{eq:interp_L_dual}
                  \end{align}
              \end{subequations}
        \item \textbf{Class $\Scal_{\mu,L}$ ($d_1 = d_2 = d$):} A pair $(\bm{x}, \bm{y})$ is $\Scal_{\mu,L}$-interpolable (i.e., $\bm{y} = M \bm{x}$ for some $M \in \Scal_{\mu,L}$) if and only if:
              \begin{subequations}
                  \label{eq:interp_S}
                  \begin{align}
                      \bm{x}^\top \bm{y} - \bm{y}^\top \bm{x}        & = 0, \label{eq:interp_S_sym}       \\
                      (\bm{y} - \mu \bm{x})^\top (L \bm{x} - \bm{y}) & \succeq 0. \label{eq:interp_S_sec}
                  \end{align}
              \end{subequations}
              (Since $M = M^\top$ for $M \in \Scal_{\mu,L}$, any adjoint evaluations $\bm{q} = M^\top \bm{p}$ are incorporated by replacing $(\bm{x}, \bm{y})$ with the concatenated matrices $([\bm{x}, \bm{p}], [\bm{y}, \bm{q}])$ in~\eqref{eq:interp_S}.)
    \end{enumerate}
\end{lemma}

\begin{remark}[Extensions to Other Operator Classes]
    \label{rem:other_classes}
    While we focus here on $\Lcal_L$ and $\Scal_{\mu,L}$, the SDP reformulation below extends directly to any operator class admitting quadratic interpolation conditions in the sequence inner products (including future interpolation conditions developed for other structured system classes). For instance, interpolation conditions for skew-symmetric operators are established in~\cite{bousselmi2024interpolation}, and generalizations to wider classes of operators (such as operators with bounded singular-value ranges) are developed in~\cite{bousselmi2025convex}.
\end{remark}

Applying Lemma~\ref{lem:interp_sector} to each operator in~\eqref{eq:abstract_seq_pep} replaces the matrix existence constraints with quadratic constraints on the sequence matrices, yielding the following Quadratically Constrained Quadratic Program (QCQP).

\begin{proposition}[QCQP Formulation]
    \label{prop:qcqp}
    Let each of $\Fcal_A, \Fcal_B, \Fcal_Q, \Fcal_R, \Fcal_S$ be either $\Lcal_L$ or $\Scal_{\mu,L}$ from Lemma~\ref{lem:interp_sector}. The worst-case value $\rho^*$ defined in~\eqref{eq:abstract_seq_pep} equals the optimal value of the QCQP obtained from~\eqref{eq:abstract_seq_pep} by replacing each matrix existence constraint with its quadratic interpolation conditions from Lemma~\ref{lem:interp_sector}:
    \begin{align}
                            & \rho^* = \sup_{n, m \ge 1,\; \Psi_{\mathrm{x}},\, \Psi_{\mathrm{u}}} \quad  \Phi(\bm{x}, x_N, \bm{u}) \nonumber              \\
        \mathrm{s.t.} \quad & \|x_0\|^2 \le 1, \quad \text{\eqref{eq:kkt_lin_x}--\eqref{eq:kkt_lin_N}}, \label{eq:qcqp_pep}                                \\
                            & \text{Lemma~\ref{lem:interp_sector} conditions for } A, B, Q, S, R\text{ on }\Psi_{\mathrm{x}}, \Psi_{\mathrm{u}}. \nonumber
    \end{align}
\end{proposition}

Notice in~\eqref{eq:qcqp_pep} that for $B \in \Lcal_{L_B}$, the conditions~\eqref{eq:interp_L} involve only inner products within $\R^m$ ($\bm{u}^\top \bm{q}_B, \bm{u}^\top \bm{u}, \bm{q}_B^\top \bm{q}_B$) and within $\R^n$ ($\bm{y}_B^\top \bm{p}, \bm{y}_B^\top \bm{y}_B, \bm{p}^\top \bm{p}$), with no cross inner products between $\R^m$ and $\R^n$. This lets us lift state-space and input-space sequences into two separate Gram matrices.

\subsection{The Gram Matrix SDP Formulation}
\label{subsec:gram_sdp}

Problem~\eqref{eq:qcqp_pep} is still a nonconvex QCQP in the vector sequences, but its objective, initial-state bound, and interpolation constraints depend on the sequences only through pairwise inner products. We therefore linearize~\eqref{eq:qcqp_pep} using positive semidefinite Gram matrices~\cite{taylor2017smooth,bousselmi2024interpolation}.

From the sequence matrices $\Psi_{\mathrm{x}}$ and $\Psi_{\mathrm{u}}$ in~\eqref{eq:psi_matrices}, we form the two positive semidefinite Gram matrices of inner products:
\begin{equation}
    \label{eq:gram_defs}
    G_{\mathrm{x}} := \Psi_{\mathrm{x}}^\top \Psi_{\mathrm{x}} \in \Sym^{d_{\mathrm{x}}}_+, \qquad G_{\mathrm{u}} := \Psi_{\mathrm{u}}^\top \Psi_{\mathrm{u}} \in \Sym^{d_{\mathrm{u}}}_+.
\end{equation}
Note that while the state and input dimensions $n$ and $m$ are free decision variables in~\eqref{eq:abstract_wc_lqr}, the sizes $d_{\mathrm{x}} \times d_{\mathrm{x}}$ and $d_{\mathrm{u}} \times d_{\mathrm{u}}$ of the Gram matrices depend only on the horizon $N$.

By definition of~\eqref{eq:gram_defs}, every inner-product matrix in~\eqref{eq:qcqp_pep} corresponds directly to a sub-block of $G_{\mathrm{x}}$ or $G_{\mathrm{u}}$. If two matrices $\bm{v} = \Psi_{\mathrm{x}} S_{\bm{v}}$ and $\bm{w} = \Psi_{\mathrm{x}} S_{\bm{w}}$ are formed from columns of $\Psi_{\mathrm{x}}$ using constant matrices $S_{\bm{v}}, S_{\bm{w}}$, we write $[G_{\mathrm{x}}]_{\bm{v}, \bm{w}} := S_{\bm{v}}^\top G_{\mathrm{x}} S_{\bm{w}} = \bm{v}^\top \bm{w}$ (and similarly for $G_{\mathrm{u}}$). Hence all conditions in Lemma~\ref{lem:interp_sector} become linear equalities and LMIs in $(G_{\mathrm{x}}, G_{\mathrm{u}})$. For example, \eqref{eq:interp_L} for $A \in \Lcal_{L_A}$ reads $[G_{\mathrm{x}}]_{\bm{x}, \bm{q}_A} = [G_{\mathrm{x}}]_{\bm{y}_A, \bm{p}}$, $L_A^2 [G_{\mathrm{x}}]_{\bm{x}, \bm{x}} - [G_{\mathrm{x}}]_{\bm{y}_A, \bm{y}_A} \succeq 0$, and $L_A^2 [G_{\mathrm{x}}]_{\bm{p}, \bm{p}} - [G_{\mathrm{x}}]_{\bm{q}_A, \bm{q}_A} \succeq 0$. With a slight abuse of notation, any admissible quadratic performance criterion $\Phi$ is similarly expressed as a linear trace function $\Phi(G_{\mathrm{x}}, G_{\mathrm{u}})$.

Next, we translate the linear KKT equations~\eqref{eq:kkt_lifted_linear} into the Gram matrix representation. Collecting all state-space equalities~\eqref{eq:kkt_lin_x}, \eqref{eq:kkt_lin_p}, \eqref{eq:kkt_lin_N} and input-space equalities~\eqref{eq:kkt_lin_u}, we can write~\eqref{eq:kkt_lifted_linear} in matrix form as:
\begin{equation}
    \label{eq:kkt_incidence}
    \Psi_{\mathrm{x}} E_{\mathrm{x}}^\top = 0, \qquad \Psi_{\mathrm{u}} E_{\mathrm{u}}^\top = 0,
\end{equation}
where $E_{\mathrm{x}}$ and $E_{\mathrm{u}}$ are sparse coefficient matrices of full row rank whose rows encode the coefficients of each linear equation in~\eqref{eq:kkt_lifted_linear}. Since $\|\Psi_{\mathrm{x}} E_{\mathrm{x}}^\top\|_F^2 = \tr(E_{\mathrm{x}} G_{\mathrm{x}} E_{\mathrm{x}}^\top)$, \eqref{eq:kkt_incidence} holds if and only if $E_{\mathrm{x}} G_{\mathrm{x}} E_{\mathrm{x}}^\top = 0$ and $E_{\mathrm{u}} G_{\mathrm{u}} E_{\mathrm{u}}^\top = 0$.

To reduce the SDP size and avoid degenerate equality constraints on the semidefinite cone, we project $(G_{\mathrm{x}}, G_{\mathrm{u}})$ onto $\ker(E_{\mathrm{x}})$ and $\ker(E_{\mathrm{u}})$. Let $V_{\mathrm{x}} \in \R^{d_{\mathrm{x}} \times r_{\mathrm{x}}}$ and $V_{\mathrm{u}} \in \R^{d_{\mathrm{u}} \times r_{\mathrm{u}}}$ have orthonormal columns spanning $\ker(E_{\mathrm{x}})$ and $\ker(E_{\mathrm{u}})$, where $r_{\mathrm{x}} = \dim \ker(E_{\mathrm{x}})$ and $r_{\mathrm{u}} = \dim \ker(E_{\mathrm{u}})$. Any positive semidefinite pair $(G_{\mathrm{x}}, G_{\mathrm{u}})$ satisfying the KKT equalities is parameterized by $W_{\mathrm{x}} \in \Sym^{r_{\mathrm{x}}}_+$ and $W_{\mathrm{u}} \in \Sym^{r_{\mathrm{u}}}_+$ via:
\begin{equation}
    \label{eq:nullspace_reduction}
    G_{\mathrm{x}} = V_{\mathrm{x}} W_{\mathrm{x}} V_{\mathrm{x}}^\top, \qquad G_{\mathrm{u}} = V_{\mathrm{u}} W_{\mathrm{u}} V_{\mathrm{u}}^\top.
\end{equation}
This parameterization satisfies the KKT equalities~\eqref{eq:kkt_lifted_linear} by construction while eliminating redundant scalar variables (reducing the SDP matrix dimensions from $d_{\mathrm{x}} = 6N+3$ and $d_{\mathrm{u}} = 3N$ to $r_{\mathrm{x}} = 4N+2$ and $r_{\mathrm{u}} = 2N$ via the $2N+1$ state-space equalities in~\eqref{eq:kkt_lifted_linear}, including $p_0 = y_{Q,0} + q_{A,0}$, or $r_{\mathrm{x}} = 3N+1$ and $r_{\mathrm{u}} = N$ when $Q, R, S$ are isotropic).

Combining these elements yields our main result, which reformulates the worst-case LQR problem~\eqref{eq:abstract_wc_lqr} as an exact convex SDP.

\begin{theorem}[Exact Convex SDP Formulation]
    \label{thm:exact_sdp}
    Let each of $\Fcal_A, \Fcal_B, \Fcal_Q, \Fcal_R, \Fcal_S$ be either $\Lcal_L$ or $\Scal_{\mu,L}$ from Lemma~\ref{lem:interp_sector} (with $\Fcal_B = \Lcal_{L_B}$ for some $L_B > 0$, $\Fcal_Q, \Fcal_S \subset \Sym_+$ and $\Fcal_R \subset \Scal_{\mu_R, L_R}$ for some $\mu_R > 0$), and let $\Phi$ be any quadratic criterion as in Section~\ref{sec:lqr_formulation} (hence linear in $(G_{\mathrm{x}}, G_{\mathrm{u}})$). The single-trajectory worst-case value $\rho^*$ defined in~\eqref{eq:abstract_wc_lqr} equals the optimal value of the following convex SDP (see Corollary~\ref{cor:coupled_sdp} for coupled trajectories):
    \begin{align}
                            & \rho^* = \sup_{W_{\mathrm{x}} \succeq 0, \; W_{\mathrm{u}} \succeq 0} \quad \Phi(G_{\mathrm{x}}, G_{\mathrm{u}}) \nonumber                                           \\
        \textrm{s.t.} \quad & G_{\mathrm{x}} = V_{\mathrm{x}} W_{\mathrm{x}} V_{\mathrm{x}}^\top, \quad G_{\mathrm{u}} = V_{\mathrm{u}} W_{\mathrm{u}} V_{\mathrm{u}}^\top, \label{eq:kkt_pep_sdp} \\
                            & [G_{\mathrm{x}}]_{x_0, x_0} \le 1, \nonumber                                                                                                                         \\
                            & \text{Lemma~\ref{lem:interp_sector} constraints for } \Fcal_A, \Fcal_B, \Fcal_Q, \Fcal_R, \Fcal_S \nonumber                                                          \\
                            & \text{expressed in terms of } (G_{\mathrm{x}}, G_{\mathrm{u}}). \nonumber
    \end{align}
    Moreover, from any optimal solution $(G_{\mathrm{x}}^*, G_{\mathrm{u}}^*)$ of~\eqref{eq:kkt_pep_sdp}, setting $n := \max(1, \rk(G_{\mathrm{x}}^*)) \le r_{\mathrm{x}}$ and $m := \max(1, \rk(G_{\mathrm{u}}^*)) \le r_{\mathrm{u}}$ (where $r_{\mathrm{x}} = \dim\ker(E_{\mathrm{x}})$ and $r_{\mathrm{u}} = \dim\ker(E_{\mathrm{u}})$ are the reduced Gram sizes in~\eqref{eq:nullspace_reduction}), one can explicitly reconstruct a realization $(A^*, B^*, Q^*, R^*, S^*) \in \Fcal_A \times \Fcal_B \times \Fcal_Q \times \Fcal_R \times \Fcal_S$ of state dimension $n$ and input dimension $m$, together with an initial state $x_0^* \in \R^n$ ($\|x_0^*\| \le 1$), whose unique optimal LQR trajectory attains the worst-case value $\rho^*$. (We take $\Fcal_B = \Lcal_{L_B}$ because rectangular $B$ separates $\R^n$ and $\R^m$ into two Gram matrices. If $m = n$ and $B \in \Scal_{\mu,L}$, the same result holds by merging $\Psi_{\mathrm{u}}$ into a single Gram matrix $G_{\mathrm{x}}$.)
\end{theorem}
\begin{proof}
    For any feasible realization $(A, B, Q, R, S)$ of dimensions $(n, m)$ and optimal LQR trajectory starting from $\|x_0\|^2 \le 1$, the resulting Gram matrices $G_{\mathrm{x}} = \Psi_{\mathrm{x}}^\top \Psi_{\mathrm{x}}$ and $G_{\mathrm{u}} = \Psi_{\mathrm{u}}^\top \Psi_{\mathrm{u}}$ satisfy all constraints of~\eqref{eq:kkt_pep_sdp}, so $\rho^*$ is bounded above by the optimal value of~\eqref{eq:kkt_pep_sdp}. Moreover, because $\|x_0\|^2 \le 1$, $\mu_R > 0$, and every operator class is bounded, comparing with the zero-input trajectory bounds the optimal cost and hence every state, input, and co-state norm. (The lower bound $\mu_R > 0$ is needed here both to keep the LQR inputs unique and to prevent inputs from growing without bound as $R \to 0$.) Thus the feasible set of~\eqref{eq:kkt_pep_sdp} is compact, so the maximum is attained.

    Conversely, let $(G_{\mathrm{x}}^*, G_{\mathrm{u}}^*)$ be feasible for~\eqref{eq:kkt_pep_sdp} with ranks $n = \rk(G_{\mathrm{x}}^*)$ and $m = \rk(G_{\mathrm{u}}^*)$ (taking $n \ge 1$ and $m \ge 1$ by zero-padding if either Gram matrix is zero). By full-rank Cholesky or spectral factorization, there exist matrices $\Psi_{\mathrm{x}}^* \in \R^{n \times d_{\mathrm{x}}}$ and $\Psi_{\mathrm{u}}^* \in \R^{m \times d_{\mathrm{u}}}$ such that $G_{\mathrm{x}}^* = (\Psi_{\mathrm{x}}^*)^\top \Psi_{\mathrm{x}}^*$ and $G_{\mathrm{u}}^* = (\Psi_{\mathrm{u}}^*)^\top \Psi_{\mathrm{u}}^*$. Since $E_{\mathrm{x}} V_{\mathrm{x}} = 0$ and $E_{\mathrm{u}} V_{\mathrm{u}} = 0$, we have $\|\Psi_{\mathrm{x}}^* E_{\mathrm{x}}^\top\|_F^2 = \tr(E_{\mathrm{x}} G_{\mathrm{x}}^* E_{\mathrm{x}}^\top) = 0$ and $\|\Psi_{\mathrm{u}}^* E_{\mathrm{u}}^\top\|_F^2 = 0$, so the extracted vector sequences satisfy the linear KKT equations~\eqref{eq:kkt_lifted_linear} exactly.

    By Lemma~\ref{lem:interp_sector}, the interpolation constraints in~\eqref{eq:kkt_pep_sdp} guarantee the existence of matrices $A^* \in \Fcal_A$, $B^* \in \Fcal_B$, $Q^* \in \Fcal_Q$, $S^* \in \Fcal_S$, and $R^* \in \Fcal_R$ satisfying the operator outputs~\eqref{eq:lifted_vars}. Substituting these into~\eqref{eq:kkt_lifted_linear} demonstrates that the extracted sequences satisfy the KKT system~\eqref{eq:kkt_system} for $(A^*, B^*, Q^*, R^*, S^*)$. Finally, since $Q^* \succeq 0, S^* \succeq 0$, and $R^* \succeq \mu_R I_m \succ 0$, the LQR problem~\eqref{eq:lqr_primal} is strictly convex, so the extracted trajectory is its unique global minimizer and attains $\Phi(G_{\mathrm{x}}^*, G_{\mathrm{u}}^*)$.
\end{proof}

In practice, once an optimal Gram pair $(G_{\mathrm{x}}^*, G_{\mathrm{u}}^*)$ is obtained from~\eqref{eq:kkt_pep_sdp}, extracting an explicit worst-case realization $(A^*, B^*, Q^*, R^*, S^*)$ and certifying the bound proceeds in two steps:
\begin{enumerate}[wide]
    \item \emph{Sequence Factorization:} Compute the spectral or Cholesky factorizations $G_{\mathrm{x}}^* = (\Psi_{\mathrm{x}}^*)^\top \Psi_{\mathrm{x}}^*$ and $G_{\mathrm{u}}^* = (\Psi_{\mathrm{u}}^*)^\top \Psi_{\mathrm{u}}^*$ to recover the vector sequences in $\R^n$ and $\R^m$, where $n := \rk(G_{\mathrm{x}}^*)$ and $m := \rk(G_{\mathrm{u}}^*)$. To obtain a minimal-dimension realization $(n, m)$ that is easier to interpret, one can first apply the trace heuristic~\cite{fazel2001rank} by minimizing $\tr(W_{\mathrm{x}}) + \tr(W_{\mathrm{u}})$ subject to keeping $\Phi(G_{\mathrm{x}}, G_{\mathrm{u}}) = \rho^*$.
    \item \emph{Matrix Recovery and Riccati Verification:} With the vector sequences fixed in $\R^n$ and $\R^m$, recover $(A^*, B^*, Q^*, R^*, S^*)$ in their respective classes by solving small convex feasibility problems enforcing~\eqref{eq:lifted_vars} (for instance, finding $A^* \in \Fcal_A$ such that $A^* \bm{x}^* = \bm{y}_A^*$ and $(A^*)^\top \bm{p}^* = \bm{q}_A^*$). Simulating the standard backward Riccati recursion~\eqref{eq:riccati_recursion} on the resulting realization from $x_0^*$ then yields a primal lower bound $\rho_{\mathrm{primal}} \le \rho^* \le \rho_{\mathrm{dual}}$, where $\rho_{\mathrm{dual}}$ is the dual upper bound returned by the SDP solver, confirming the SDP bound to solver accuracy.
\end{enumerate}

Because the constraints in~\eqref{eq:kkt_pep_sdp} are independent of $\Phi$, different single-trajectory problems change only the linear objective, and the same lifting extends to coupled trajectories on a shared plant $(A, B)$ with $O(N)$ (or $O(M)$) Gram size:

\begin{corollary}[Coupled Trajectories]
    \label{cor:coupled_sdp}
    Consider a finite family of LQR trajectories $\ell \in \mathcal{I}$ on the same unknown plant $(A, B) \in \Fcal_A \times \Fcal_B$, each with horizon $N_\ell$ and weights $(Q^{(\ell)}, R^{(\ell)}, S^{(\ell)}) \in \Fcal_Q^{(\ell)} \times \Fcal_R^{(\ell)} \times \Fcal_S^{(\ell)}$ satisfying Theorem~\ref{thm:exact_sdp}, linked by linear sequence equalities (e.g., a shared $x_0$) and a linear normalization in $(G_{\mathrm{x}}, G_{\mathrm{u}})$. Stacking all trajectories into $(\Psi_{\mathrm{x}}, \Psi_{\mathrm{u}})$, projecting onto the null space of all KKT and coupling equalities, and applying Lemma~\ref{lem:interp_sector} to the concatenated data of each shared operator (using separate constraints for independent weights, or stacked data when sharing $S = Q$ or weights across $\ell$) yields an exact convex SDP for any linear criterion $\Phi(G_{\mathrm{x}}, G_{\mathrm{u}})$. Factoring any optimal $(G_{\mathrm{x}}^*, G_{\mathrm{u}}^*)$ of ranks $(n, m)$ recovers one plant $(A^*, B^*)$ attaining the bound (checking attainment per problem when the normalization differs from $\|x_0\|^2 \le 1$).
\end{corollary}

\begin{proof}
    The proof follows the same steps as Theorem~\ref{thm:exact_sdp}. Factoring any feasible Gram pair $(G_{\mathrm{x}}^*, G_{\mathrm{u}}^*)$ recovers vector sequences satisfying all KKT and coupling equalities. Applying Lemma~\ref{lem:interp_sector} to the concatenated data matrices guarantees a single pair $(A^*, B^*) \in \Fcal_A \times \Fcal_B$ consistent with all trajectories $\ell \in \mathcal{I}$ simultaneously, as well as the corresponding weights. By strict convexity of each LQR subproblem, every extracted trajectory is uniquely optimal for its horizon, initial state, and weights on $(A^*, B^*)$.
\end{proof}

\begin{remark}[Nonconvex Operator Classes and Fixed Matrices]
    \label{rem:nonconvex_classes}
    Theorem~\ref{thm:exact_sdp} relies on free dimensions $(n, m)$ in~\eqref{eq:abstract_wc_lqr} and orthogonal invariance of the classes in Lemma~\ref{lem:interp_sector}. Other constraints introduce nonconvex rank constraints:
    \begin{enumerate}[wide]
        \item \emph{Fixed Dimensions and Rank Bounds:} Fixing $n \le n_{\max}$, $m \le m_{\max}$, or $\rk(B) \le k$ adds nonconvex rank constraints (e.g., on $G_{\mathrm{x}}$, $G_{\mathrm{u}}$, or $[G_{\mathrm{x}}]_{\bm{y}_B, \bm{y}_B}$), even though fixing dimensions alone still keeps orthogonal invariance. Dropping them gives a convex upper bound, which may not be exact. Exact solutions can be computed with branch-and-bound PEP methods~\cite{dasgupta2024branch}.
        \item \emph{Fixed Non-Isotropic Weights:} When $Q, R \succ 0$ and $S = L_S Q$, the change of coordinates $\tilde{x}_{t} = Q^{1/2} x_{t}$, $\tilde{u}_{t} = R^{1/2} u_{t}$ reduces~\eqref{eq:lqr_primal} to weights $(I_n, I_m, L_S I_n)$ with $\tilde{A} = Q^{1/2} A Q^{-1/2}$ and $\tilde{B} = Q^{1/2} B R^{-1/2}$. Theorem~\ref{thm:exact_sdp} then applies directly only if the norm bounds on $(A, B)$, the criterion $\Phi$, and $\|x_0\|_Q^2 \le 1$ are all written in these weighted coordinates with free dimensions. In contrast, keeping Euclidean norm bounds, or fixing matrices that cannot be removed by scaling (such as singular $Q$ or $S \neq L_S Q$), fixes $n$ and a basis of $\R^n$. Encoding such a matrix exactly requires a rank constraint as in~\cite{couthures2026worst}, whereas relaxing $Q$ into $\Scal_{\mu_Q, L_Q}$ gives a convex upper bound.
    \end{enumerate}
\end{remark}

\begin{remark}[Scaling of Isotropic Weights]
    \label{rem:weight_scaling}
    For any isotropic weights $Q = q I_n$, $R = r I_m$, and $S = s I_n$ ($q, r > 0$, $s \ge 0$), dividing~\eqref{eq:lqr_primal} by $q$ and rescaling $\tilde{u}_{t} = \sqrt{r/q}\, u_{t}$ and $\tilde{B} = \sqrt{q/r}\, B$ reduces the problem to weights $(I_n, I_m, (s/q) I_n)$. This leaves $A$ and the state trajectory unchanged, replaces the input bound $L_B$ by $L_B \sqrt{q/r}$, and scales the bound on quadratic input criteria by $q/r$ (since $u_t = \sqrt{q/r}\,\tilde{u}_t$). In particular, when $s = q$, fixing $Q = S = I_n$ and $R = I_m$ is without loss of generality; in Theorems~\ref{thm:first_step_amplification} and~\ref{thm:horizon} below, we state the general isotropic scaling $(q, r, s)$ explicitly.
\end{remark}

\section[Single-Trajectory Worst-Case Analysis]{Single-Trajectory Worst-Case Analysis}
\label{sec:single_traj}

In this section, we apply Theorem~\ref{thm:exact_sdp} to first-step state amplification (Section~\ref{subsec:app_inflation}) and actuator ringing (Section~\ref{subsec:app_ringing}), comparing each exact SDP bound and reconstructed plant $(A^*, B^*)$ against scalar or uncontrolled baselines. All SDPs are formulated in CVXPY~\cite{diamond2016cvxpy} and solved with MOSEK~\cite{mosek2026}. On a standard laptop, single-trajectory SDPs solve in under $1\,\mathrm{s}$ for $N \le 16$, and coupled SDPs solve in a few seconds for $N \le 12$. We factor the Gram matrices with a $10^{-5}$ to $10^{-9}$ singular-value cutoff and check every extracted plant against~\eqref{eq:riccati_recursion} (relative error below $10^{-4}$). Code, timing benchmarks, and an interactive demo for the four examples are available in~\cite{couthures2026code}.

\begin{figure}[t]
    \centering
    \includegraphics[width=0.92\linewidth]{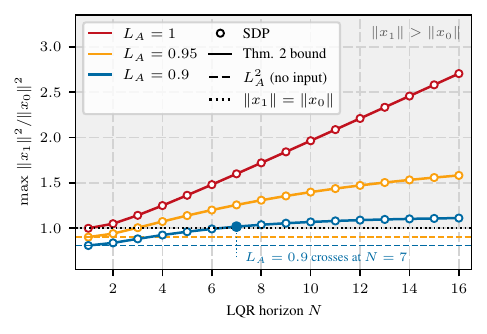}
    \caption{First-step state amplification of optimal finite-horizon LQR in contractive systems ($A \in \Lcal_{L_A}$, $B \in \Lcal_1$, unit isotropic weights $Q = S = I_n$, $R = I_m$ via Remark~\ref{rem:weight_scaling}): worst-case $\|x_1^*\|^2/\|x_0^*\|^2$ vs.\ LQR planning horizon $N$ for $L_A \in \{0.9, 0.95, 1\}$. Markers: SDP values; solid lines: closed form of Theorem~\ref{thm:first_step_amplification}; dashed lines: open-loop ceilings $L_A^2$; dotted line: $\|x_1\| = \|x_0\|$.}
    \label{fig:inflation_bound}
\end{figure}

\begin{figure}[t]
    \centering
    \includegraphics[width=0.92\linewidth]{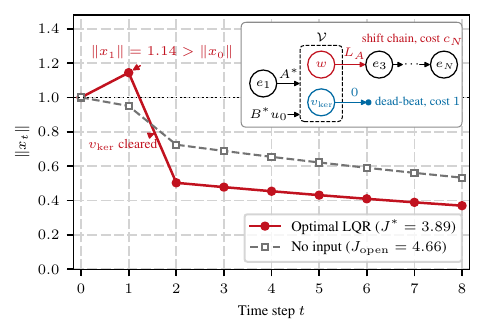}
    \caption{State norms $\|x_{t}\|$ on the reconstructed worst-case system ($L_A = 0.95$, $N = 8$) under optimal LQR and with no input ($u \equiv 0$). Optimal LQR pushes $\|x_1\|$ above $\|x_0\|$ to lower the total cost ($J^* = 3.89$ vs.\ $J_{\mathrm{open}} = 4.66$). Inset: the kernel-shift structure (Lemma~\ref{lem:shift_chain}), where $u_0$ shifts energy from the costly shift direction $w$ into the dead-beat mode $v_{\ker}$, which vanishes at $t = 2$.}
    \label{fig:inflation_traj}
\end{figure}

\subsection{First-Step State Amplification in Contractive Systems}
\label{subsec:app_inflation}

We begin with problem \hyperref[P1]{(P1)}, the first-step amplification of an optimal LQR trajectory on a contractive plant. Transient growth has been studied using Lyapunov analysis and infinite-horizon cheap-control limits~\cite{sussmann1991peaking, whidborne2007minimization, mckernan2007linear, polyak2016large, francis1978bounded}. Similarly, observer-based feedback can also exhibit transient energy growth~\cite{hemati2018performance}. Here we seek the exact worst case across a class of unknown plants. For $A\in\Lcal_{L_A}$ with $L_A\le 1$, the uncontrolled trajectory satisfies $\|A^t x_0\|\le L_A^t\|x_0\|$. Moreover, with scalar dynamics $A=[a]$, $B=[b]$ and unit weights, the Riccati recursion gives $x_1=ax_0/(1+b^2P_1)$, so $|x_1|\le L_A|x_0|$. We use~\eqref{eq:abstract_wc_lqr} with $\Phi=\|x_1\|^2$ and unit isotropic weights to determine how much larger the first-step state can be in higher dimensions, relative to both $L_A\|x_0\|$ and $\|x_0\|$.

\subsubsection{Numerical PEP Results and Worst-Case System}
We first solve the SDP~\eqref{eq:kkt_pep_sdp} with LQR penalty weights $Q = S = I_n$, $R = I_m$ (general isotropic weights are handled in Theorem~\ref{thm:first_step_amplification}) and the objective of maximizing the first-step state norm squared:
\begin{equation*}
    \Phi(G_{\mathrm{x}}, G_{\mathrm{u}}) := \|x_1\|^2 = [G_{\mathrm{x}}]_{x_1, x_1},
\end{equation*}
over $A \in \Lcal_{L_A}$, $B \in \Lcal_{L_B}$, and $\|x_0\|^2 \le 1$. Fig.~\ref{fig:inflation_bound} shows the resulting worst-case bound $\rho^*$ as a function of the LQR planning horizon $N$ for $L_A \in \{0.9, 0.95, 1\}$ and $L_B = 1$.

Contrary to the scalar bound, the worst-case state norm satisfies $\|x_1^*\|^2 > L_A^2 \|x_0^*\|^2$ for every horizon $N \ge 2$, and grows monotonically with $N$ (reaching $\|x_1^*\|^2 = 2.705$ at $N = 16$ for $L_A = 1$). Even for a strictly contractive plant with $L_A = 0.9$, where the uncontrolled state norm drops to at most $\|x_1^{\mathrm{open}}\|^2 = 0.81$, the closed-loop norm at $t = 1$ exceeds the initial norm ($\|x_1^*\| > 1$) as soon as the LQR horizon reaches $N \ge 7$ (Fig.~\ref{fig:inflation_bound}). Thus, longer planning horizons $N$ increase the worst-case first-step amplification over the plant class (steadily for $L_A = 1$, and up to a finite limit above $1$ for $L_A < 1$). Solving the SDP for later steps $2 \le t \le N - 1$ confirms that amplification above $L_A^{2t}$ persists (for example, at $L_A = 1$ and $N = 8$, $\max \|x_2\|^2 = 1.713$ versus $\max \|x_1\|^2 = 1.721$), peaking at $t = 1$ and returning to $L_A^{2N}$ at $t = N$. Because worst-case plants for $t \ge 2$ involve multiple inputs and coupled multi-step actuation, we focus our analytical proof on the largest peak at $t = 1$.

To understand the geometric mechanism behind this amplification, we reconstruct the worst-case system from the optimal Gram matrices (Section~\ref{subsec:gram_sdp}). For every tested horizon $N \ge 2$, the SDP yields the same pattern of dimension $n = N + 1$ and $m = 1$, with a one-dimensional kernel inside $\Vcal = \operatorname{span}\{e_2, e_{N+1}\}$ (only the orientation of $A^* x_0^*$ and $B^*$ in $\Vcal$ varies with $N$). Choosing an orthonormal basis of $\Vcal$ with $e_2 = w$ (row-space direction) and $e_{N+1} = v_{\ker}$ (kernel direction), the reconstructed $N = 4$, $L_A = L_B = 1$ realization in $\R^5$ takes the simple form:
\begin{equation*}
    A^* = \begin{bmatrix}
        0     & 0 & 0 & 1 & 0 \\
        0.770 & 0 & 0 & 0 & 0 \\
        0     & 1 & 0 & 0 & 0 \\
        0     & 0 & 1 & 0 & 0 \\
        0.638 & 0 & 0 & 0 & 0
    \end{bmatrix}\!\!, \, \,
    B^* = \begin{bmatrix}
        0 \\ 0.516 \\ 0 \\ 0 \\ -0.856
    \end{bmatrix}\!\!,
\end{equation*}
with initial state $x_0^* = e_1$, where $\{e_i\}_{i=1}^{N+1}$ is the canonical basis of $\R^{N+1}$. Column~5 of $A^*$ is zero ($A^* e_5 = 0$), while columns~2--4 form the unit shift chain $e_2 \to e_3 \to e_4 \to e_1$. Under the optimal LQR input ($u_0^* = -0.373$ and $u_{t}^* = 0$ for $t \ge 1$), the first-step norm increases to $\|x_1^*\|^2 = 1.25$, while the subsequent state norms remain constant at $\|x_{t}^*\| = 0.577$ for $t \ge 2$ (since $L_A = 1$), reducing the total LQR cost from $J_{\mathrm{open}}(x_0^*) = 3.78$ to $J^*(x_0^*) = 3.39$.

\subsubsection{PEP-Guided Analytical Characterization}
Looking at $(A^*, B^*)$ across horizons shows three main features:
\begin{itemize}[wide]
    \item \emph{Decomposition into Kernel and Shift Subspaces:} At $t = 0$, $A^* x_0^* \in \Vcal$ and $\mathrm{range}(B^*) \subseteq \Vcal$, where $\Vcal := \operatorname{span}\{e_2, e_{N+1}\}$. From $t = 1$ onward (by Lemma~\ref{lem:shift_chain} below, $u_t^* = 0$ for all $t \ge 1$, so the state evolves only through $A^*$ after $t = 1$), $A^*$ splits $\Vcal$ into two orthogonal directions: a kernel direction $v_{\ker} = e_{N+1}$ ($A^* v_{\ker} = 0$), and a row-space direction $w = e_2$ shifted along $e_2 \to e_3 \to \dots \to e_N$ ($A^* e_j = L_A e_{j+1}$ for $2 \le j \le N-1$). Mapping $e_N$ back to $e_1$ via $A^* e_N = L_A e_1$ (the $(1,4)$ entry above) reuses $e_1$ after the initial step, keeping $n = N + 1$ without changing the cost-to-go.

    \item \emph{Cost-to-Go Asymmetry on $\Vcal$:} Any component along $w$ travels along $e_3 \to \dots \to e_N \to e_1$ until $t = N$ (scaled by $L_A$ at each step), accumulating a cost proportional to $c_N(L_A, s/q) := \sum_{j=0}^{N-2} L_A^{2j} + \frac{s}{q} L_A^{2(N-1)}$ (equal to $N$ when $L_A = 1$, $s = q$). By contrast, any component along the dead-beat mode $v_{\ker}$ vanishes at $t = 2$ and is penalized only at $t = 1$.

    \item \emph{Actuator Alignment:} Since $B^* \in \Vcal$ has nonzero components along both $w$ and $v_{\ker}$, applying $u_0^*$ at $t = 0$ to reduce the costly component along $w$ also pushes the state along $v_{\ker}$. Because the one-step penalty along $v_{\ker}$ is smaller than the future cost saved along $w$, this trade-off reduces $J^*(x_0^*)$ while raising $\|x_1^*\|$ above $\|x_0^*\|$ (Fig.~\ref{fig:inflation_traj}).
\end{itemize}

To formalize this shift structure, which will also appear in Section~\ref{sec:comparative}, we introduce the following definition.

\begin{definition}[Scaled Shift Operator]
    \label{def:delay_line}
    Let $L_A > 0$ and let $v_1, \dots, v_K \in \R^n$ ($K \ge 2$) be orthonormal vectors. A matrix $A \in \R^{n \times n}$ acts as a \emph{$K$-stage scaled shift} on $v_1, \dots, v_K$ if
    \begin{equation*}
        A v_j = L_A v_{j+1}, \qquad j = 1, \dots, K - 1,
    \end{equation*}
    (also called a delay line when $L_A = 1$). It is \emph{nilpotent} if $A v_K = 0$, and \emph{cyclic} if $A v_K = L_A v_1$. More generally, a \emph{block scaled shift} of width $d$ applies this rule in parallel to $d$ mutually orthogonal chains.
\end{definition}

This structure generalizes to a family of kernel-shift plants for any horizon $N \ge 2$ and general isotropic weights $Q = q I_n$, $R = r I_m$, $S = s I_n$. This yields the following cost-to-go lemma and exact closed-form theorem (proved in Appendix~\ref{app:inflation_proof}).

\begin{lemma}[Cost-to-Go on the Kernel-Shift Structure]
    \label{lem:shift_chain}
    For $N \ge 2$ and $L_A > 0$, suppose $A \in \R^{(N+1) \times (N+1)}$ maps $x_0 = e_1$ into $\Vcal = \operatorname{span}\{e_2, e_{N+1}\}$, where $\Vcal$ is spanned by orthonormal vectors $w = e_2$ and $v_{\ker} = e_{N+1}$ satisfying $A v_{\ker} = 0$, and acts on the chain $e_2, \dots, e_N, e_1$ as an $N$-stage scaled shift (Definition~\ref{def:delay_line}): $A e_j = L_A e_{j+1}$ for $2 \le j \le N-1$ and $A e_N = L_A e_1$ (for $N = 2$, $A e_2 = L_A e_1$).

    If $\mathrm{range}(B) \subseteq \Vcal$ and $Q = q I_{N+1}$, $R = r I_m$, $S = s I_{N+1}$ with $q, r > 0$, $s \ge 0$, then for any state $x_1 = \alpha w + \beta v_{\ker} \in \Vcal$ at step $t = 1$, the optimal LQR inputs for $t \in \{1, \dots, N-1\}$ are $u_{t}^* = 0$, and the optimal cost-to-go from $x_1$ is:
    \begin{equation*}
        x_1^\top P_1 x_1 = q\big(c_N(L_A, s/q)\, \alpha^2 + \beta^2\big),
    \end{equation*}
    \begin{equation}
        c_N(L_A, s/q) := \sum_{j=0}^{N-2} L_A^{2j} + \frac{s}{q} L_A^{2(N-1)}.        \label{eq:shift_cost_to_go}
    \end{equation}
\end{lemma}

Its proof (Appendix~\ref{app:inflation_proof}) uses the orthogonality of the shift subspaces to show that any nonzero input after $t = 0$ only adds cost.

\begin{theorem}[Exact Worst-Case First-Step State Amplification]
    \label{thm:first_step_amplification}
    Let $N \ge 1$, $L_A, L_B > 0$, and isotropic weights $Q = q I_n$, $R = r I_m$, $S = s I_n$ with $q, r > 0$ and $s \ge 0$. Over all dimensions $n, m \ge 1$, nonzero initial states $x_0 \in \R^n$, and plants $(A, B) \in \Lcal_{L_A} \times \Lcal_{L_B}$, the optimal LQR trajectory~\eqref{eq:lqr_primal} satisfies, for $N \ge 2$ with $c_N := c_N(L_A, s/q)$ from~\eqref{eq:shift_cost_to_go},

    \begin{equation*}
        \sup_{\substack{n, m \ge 1,\; x_0 \neq 0 \\ A \in \Lcal_{L_A},\; B \in \Lcal_{L_B}}} \frac{\|x_1\|^2}{\|x_0\|^2} = L_A^2 \frac{(c_N + 1)\big(\tfrac{q}{r} L_B^2 (c_N + 1) + 4\big)}{4\big(\tfrac{q}{r} L_B^2 c_N + c_N + 1\big)},
    \end{equation*}
    and for $N = 1$, the supremum equals $L_A^2$. Moreover, whenever $N \ge 2$ and $c_N > 1$, the bound is attained by a single-input ($m = 1$) kernel-shift realization of Lemma~\ref{lem:shift_chain} of dimension $n = N + 1$ with $\|B^*\|_2 = L_B$ (and for $N = 1$, or $N = 2$ with $s = 0$, by the scalar uncontrolled plant $A^* = [L_A]$, $B^* = [0]$).
\end{theorem}

Theorem~\ref{thm:first_step_amplification} shows that worst-case first-step amplification depends only on $\frac{q}{r} L_B^2$ and $c_N(L_A, s/q)$ (the ratio of largest to smallest possible eigenvalues of $P_1$). At $\frac{q}{r} L_B^2 = 1$, the bound simplifies to $L_A^2\big(\frac{c_N}{8} + \frac{11}{16} + \frac{9}{16(2c_N+1)}\big)$. For general $L_B, q, r > 0$, it grows linearly in $c_N$ with slope $L_A^2 \frac{q L_B^2}{4(q L_B^2 + r)}$, ranging from $0$ as $q L_B^2 / r \to 0$ to $L_A^2 / 8$ at $q L_B^2 / r = 1$ and $L_A^2 / 4$ as $q L_B^2 / r \to \infty$. When $L_A = 1$, $c_N = N - 1 + s/q$ and the squared norm grows linearly with $N$, even without an unstable mode. When $L_A < 1$, open-loop decay caps $c_N$ at $(1 - L_A^2)^{-1}$, so the bound saturates with asymptotic scaling $\frac{q L_B^2}{4(q L_B^2 + r)(1 - L_A^2)}$ as $L_A \to 1^-$. When $L_A > 1$, $c_N$ grows exponentially with $N$: because the unstable shift mode has an exponentially large future cost, the optimal controller accepts an exponentially large first-step move along $v_{\ker}$ to reduce it. Thus optimal LQR on contractive plants can raise $\|A + B K_0\|_2$ above one by trading the costly shift chain for the dead-beat mode.

\subsection{Actuator Ringing and Non-Monotonicity in Actuator Strength}
\label{subsec:app_ringing}

For problem \hyperref[P2]{(P2)}, we retain the SDP constraints~\eqref{eq:kkt_pep_sdp} and change the criterion to cumulative input variation. Input oscillations can wear out actuators or excite unmodeled high-frequency modes~\cite{zafiriou1985digital, durand2016economic}. Such oscillations can be addressed by penalizing input increments or imposing slew-rate constraints. Prior work studies cost-volatility trade-offs on a fixed plant~\cite{mohan2021volatility}. Here we compute the worst case for nominal LQR over $A\in\Lcal_{L_A}$ and $B\in\Lcal_{L_B}$, with $Q=S=I_n$ and $R=I_m$ (general isotropic weights follow from Remark~\ref{rem:weight_scaling}). The criterion and its Gram representation are:
\begin{align}
    \label{eq:ringing_metric}
      & \Phi_{\mathrm{ring}}(G_{\mathrm{x}}, G_{\mathrm{u}}) := \sum_{t=0}^{N-2} \|u_{t+1} - u_{t}\|^2 \nonumber                                 \\
    = & \sum_{t=0}^{N-2} \big( [G_{\mathrm{u}}]_{u_{t+1}, u_{t+1}} - 2[G_{\mathrm{u}}]_{u_{t}, u_{t+1}} + [G_{\mathrm{u}}]_{u_{t}, u_{t}} \big).
\end{align}

\begin{figure}[t]
    \centering
    \includegraphics[width=0.92\linewidth]{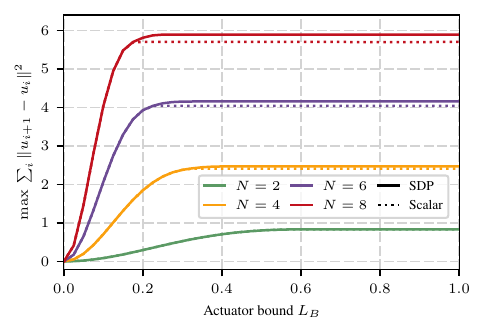}
    \caption{Worst-case actuator ringing $\Phi_{\mathrm{ring}}^* = \max$ $\sum_{t=0}^{N-2} \|u_{t+1} - u_{t}\|^2$ vs.\ the actuator bound $L_B$ ($A \in \Lcal_1$, $Q = R = S = I$), for $N \in \{2, 4, 6, 8\}$: dimension-free SDP bound (solid) and best scalar plant $n = m = 1$ (dotted).}
    \label{fig:ringing_LB}
\end{figure}

Fig.~\ref{fig:ringing_LB} shows the resulting dimension-free SDP bound as a function of $L_B$ for $L_A = 1$, alongside the worst scalar plant ($n = m = 1$, obtained by maximizing the scalar Riccati ringing over $a \in [-L_A, L_A]$ and $b \in [0, L_B]$). A direct bound using $\|u_{t+1} - u_{t}\|^2 \le 2(\|u_{t+1}\|^2 + \|u_{t}\|^2)$ and the zero-input cost gives $\Phi_{\mathrm{ring}} \le 4 \sum_{t=0}^{N-1} \|u_{t}\|^2 \le 4 J^*(x_0) \le 4 \sum_{t=0}^{N} L_A^{2t}$, so ringing grows at most as $O(N)$ for $L_A = 1$ and remains bounded for $L_A < 1$. We observe two main behaviors. First, higher dimensions add little ringing over scalar plants: for small $L_B$, the SDP and scalar curves agree to $10^{-7}$, before separating slightly near the plateau (where multi-dimensional plants achieve larger ringing than scalar ones). On the plateau at $L_A = 1$, multi-dimensional plants exceed the scalar optimum by only $2.3\%$ at $N = 4$ up to $5.7\%$ at $N = 16$ ($13.14$ vs.\ $12.43$). Second, the SDP optimum over $\|B\|_2 \le L_B$ reaches a plateau at a critical bound $L_B$ that decreases with $N$ (reaching $99.9\%$ of its plateau from $L_B \approx 0.58$ at $N = 2$ down to $L_B \approx 0.15$ at $N = 16$); beyond this threshold, increasing the actuator norm bound $L_B$ further does not increase ringing. The average per-step ringing $\frac{1}{N-1}\Phi_{\mathrm{ring}}$ remains between $0.82$ and $0.88$ across $N \le 16$ at $L_A = 1$ (and decays as $O(1/N)$ for $L_A < 1$), showing sustained oscillations over the full horizon. Thus Stage~1 numerical PEP already resolves the main questions without requiring a closed-form theorem.

The scalar case ($n = m = 1$) explains this plateau. When $A = [-L_A]$ and $B = [b]$ with $b \ge 0$, the closed-loop state $x_{t+1} = -L_A x_{t} / (1 + b^2 P_{t+1})$ changes sign at every step. The optimal input $u_{t} = \big(b P_{t+1} L_A / (1 + b^2 P_{t+1})\big) x_{t}$ has the same sign as $x_{t}$, so consecutive inputs also alternate in sign and $\|u_{t+1} - u_{t}\|^2 = (|u_{t+1}| + |u_{t}|)^2$. However, the total ringing~\eqref{eq:ringing_metric} is non-monotonic in the plant actuator gain $b$ (which creates the plateau once $L_B \ge b^*$). At $b = 0$, the system is uncontrollable and $u_{t} = 0$ for all $t$, which gives $\Phi_{\mathrm{ring}} = 0$. When $b$ is large, the first input $u_0$ strongly damps $x_1$, leaving little state energy for the later steps $t \ge 1$. The maximum is therefore attained at an intermediate gain $b^* \in (0, 1)$ that balances control authority and closed-loop damping. For $L_A = 1$ and a weak scalar actuator, $P_{t+1} \approx N - t$, so the cumulative decay $\prod_{t=0}^{N-1} (1 + b^2 P_{t+1})^{-1} \approx e^{-b^2 N^2/2}$ keeps the oscillation active over the horizon when $b^* = O(1/N)$. In this regime, the inputs remain of order one and the worst-case scalar ringing grows linearly with $N$ (numerically, $b^* N \to 1.63$ and $\Phi^* \approx 0.85 N$ for scalar plants, while the multi-dimensional plateau threshold decreases a bit more slowly over $N \le 16$). When $L_A < 1$, open-loop decay limits the effective horizon and $b^*$ approaches a positive constant (for instance, $b^* = 0.187$ at $L_A = 0.9$). The reconstructed multi-dimensional worst-case plants behave in the same way. At $N = 4$ and $L_A = 1$, the reconstructed plant (in dimension $n = 5$, with dominant complex eigenvalue pair $-0.70 \pm 0.58\,\mathrm{i}$) has a weak actuator of norm $\|B^*\|_2 = 0.41$ and gives $\rho^* = 2.47$, whereas scaling it to unit norm ($B^* / \|B^*\|_2$) reduces the ringing to $1.21$.

\section[Comparative Analysis via Coupled Trajectories]{Comparative Analysis via Coupled Trajectories}
\label{sec:comparative}

Many control questions compare two controllers or horizons on the \emph{same} unknown plant $(A, B)$. Using Corollary~\ref{cor:coupled_sdp}, we stack the two trajectories into $(\Psi_{\mathrm{x}}, \Psi_{\mathrm{u}})$ and apply Lemma~\ref{lem:interp_sector} to the concatenated data of $(A, B)$ to study anisotropic state-weight tuning (Section~\ref{subsec:app_tuning_paradox}) and receding-horizon sensitivity (Section~\ref{subsec:app_horizon}).

\subsection{Isotropic vs.\ Anisotropic State Penalty Tuning}
\label{subsec:app_tuning_paradox}

Problem \hyperref[P3]{(P3)} compares the state energy obtained with baseline weights $Q_0=S_0=I_n$ and heavier weights $Q,S\succeq I_n$, keeping $R=rI_m$ fixed. Weight selection often relies on tuning guidelines or black-box search for a fixed plant~\cite{bryson1975applied,alhajeri2020tuning,marco2016automatic}. Here, we instead bound the worst-case increase in state energy over a class of plants and admissible weights. We first establish the behavior under an isotropic increase, then use coupled trajectories to analyze anisotropic weights.

Suppose first that the weights are increased \emph{isotropically} to $Q = S = L_Q I_n$ with $L_Q \ge 1$. Let $(x^{(I)}, u^{(I)})$ be optimal for the baseline cost $J_I$ under $(I_n, r I_m, I_n)$ and $(x^{(Q)}, u^{(Q)})$ be optimal for the tuned cost $J_Q$ under $(L_Q I_n, r I_m, L_Q I_n)$ from the same $x_0$. By optimality, $J_I(x^{(I)}, u^{(I)}) \le J_I(x^{(Q)}, u^{(Q)})$ and $J_Q(x^{(Q)}, u^{(Q)}) \le J_Q(x^{(I)}, u^{(I)})$. Adding these two inequalities cancels all control terms $r \sum_{t=0}^{N-1} \|u_t\|^2$ and $x_0$ terms, leaving:
\begin{equation*}
    \label{eq:isotropic_monotonicity}
    (L_Q - 1) \sum_{t=1}^N \Big( \|x_{t}^{(Q)}\|^2 - \|x_{t}^{(I)}\|^2 \Big) \le 0.
\end{equation*}
Thus, for any plant $(A, B)$ and any horizon $N$, scaling the state penalty up isotropically never increases the cumulative state energy $\sum_{t=1}^N \|x_{t}\|^2$ (for scalar plants $n = 1$, standard Riccati monotonicity gives the same result even if $Q \neq S$).

In practice, however, engineers penalize some state directions more heavily than others. We therefore ask the following question: if we increase the state penalties \emph{anisotropically} by choosing symmetric matrices
\begin{equation*}
    \mu_Q I_n \preceq Q \preceq L_Q I_n, \quad \mu_Q I_n \preceq S \preceq L_Q I_n,
\end{equation*}
with $1 \le \mu_Q < L_Q$, on the same plant $(A, B) \in \Lcal_{L_A} \times \Lcal_{L_B}$ and from the same initial state $x_0$, can the tuned controller have \emph{larger} cumulative Euclidean state energy than the baseline? Specifically, we seek the worst-case relative state energy increase:
\begin{equation}
    \label{eq:aniso_metric}
    \Phi_{\mathrm{aniso}}^* := \sup \frac{\sum_{t=1}^N \big(\|x_t^{(Q)}\|^2 - \|x_t^{(I)}\|^2\big)}{\sum_{t=1}^N \|x_t^{(I)}\|^2},
\end{equation}
over all dimensions $n, m \ge 1$, plants $(A, B) \in \Lcal_{L_A} \times \Lcal_{L_B}$, weights $Q, S \in \Scal_{\mu_Q, L_Q}$, and initial states $x_0$ with $\sum_{t=1}^N \|x_t^{(I)}\|^2 > 0$.

\subsubsection{Numerical PEP Results and Worst-Case Mechanism}
To compute~\eqref{eq:aniso_metric} via Corollary~\ref{cor:coupled_sdp}, we couple the baseline trajectory $(x^{(I)}, u^{(I)}, p^{(I)})$ under $(I_n, r I_m, I_n)$ and the tuned trajectory $(x^{(Q)}, u^{(Q)}, p^{(Q)})$ under $(Q, r I_m, S)$ on the same $(A, B)$ and $x_0$. By homogeneity in $x_0$, we normalize $\sum_{t=1}^N \|x_t^{(I)}\|^2 = \sum_{t=1}^N [G_{\mathrm{x}}]_{x_t^{(I)}, x_t^{(I)}} \le 1$ (leaving $\|x_0\|$ free and omitting $p_0$; the trace heuristic selects a finite-norm plant) and maximize $\sum_{t=1}^N (\|x_t^{(Q)}\|^2 - \|x_t^{(I)}\|^2)$. Retaining $\bm{x}^{(Q)} = [x_1^{(Q)}, \dots, x_{N-1}^{(Q)}]$, $\bm{y}_Q = [Q x_1^{(Q)}, \dots, Q x_{N-1}^{(Q)}]$ (used for $N \ge 2$; at $N = 1$ only $S$ appears), and $y_S = S x_N^{(Q)}$ in $\Psi_{\mathrm{x}}$, independent $Q, S \in \Scal_{\mu_Q, L_Q}$ are enforced via Lemma~\ref{lem:interp_sector} as:
\begin{gather*}
    [G_{\mathrm{x}}]_{\bm{x}^{(Q)}, \bm{y}_Q} = [G_{\mathrm{x}}]_{\bm{y}_Q, \bm{x}^{(Q)}}, \\
    [G_{\mathrm{x}}]_{\bm{y}_Q,\bm{y}_Q} + \mu_Q L_Q [G_{\mathrm{x}}]_{\bm{x}^{(Q)},\bm{x}^{(Q)}} \preceq (\mu_Q + L_Q)[G_{\mathrm{x}}]_{\bm{x}^{(Q)},\bm{y}_Q}, \\
    [G_{\mathrm{x}}]_{y_S,y_S} + \mu_Q L_Q [G_{\mathrm{x}}]_{x_N^{(Q)},x_N^{(Q)}} \le (\mu_Q + L_Q)[G_{\mathrm{x}}]_{x_N^{(Q)},y_S},
\end{gather*}
where the condition for $S$ is scalar since $x_N^{(Q)}, y_S$ are single vectors; to force $Q = S$, we simply append $(x_N^{(Q)}, y_S)$ to $(\bm{x}^{(Q)}, \bm{y}_Q)$ as in Corollary~\ref{cor:coupled_sdp}.

\begin{figure}[t]
    \centering
    \includegraphics[width=0.92\linewidth]{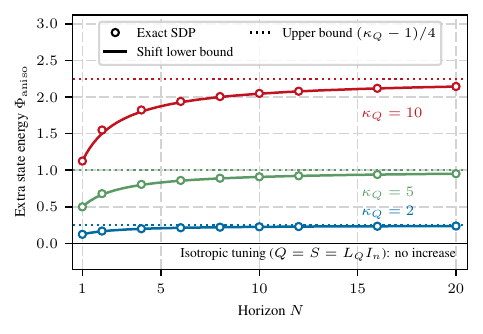}
    \caption{Worst-case relative state energy inflation $\Phi_{\mathrm{aniso}}^*$ vs.\ horizon $N$ for $L_A = L_B = r = 1$, $\mu_Q = 1$, and $L_Q = \kappa_Q \in \{2, 5, 10\}$ (note that $\Phi_{\mathrm{aniso}}^*$ also depends on the lower bound $\mu_Q$, as shown in Proposition~\ref{prop:aniso_bound}). Markers: exact SDP values; solid lines: shift lower bound~\eqref{eq:aniso_delay_curve}; dotted lines: upper bound $(\kappa_Q - 1)/4$; solid black line at $0$: isotropic tuning ($\kappa_Q = 1$).}
    \label{fig:aniso_vs_N}
\end{figure}

We solve the SDP for $L_A = L_B = r = 1$, $\mu_Q = 1$, and $L_Q = \kappa_Q \in \{2, 5, 10\}$ across horizons $N \in [1, 20]$ (where $\kappa_Q := L_Q / \mu_Q$). Fig.~\ref{fig:aniso_vs_N} (markers) shows the resulting exact worst-case bounds. Whereas isotropic tuning ($\kappa_Q = 1$) never adds state energy (worst-case $\Phi_{\mathrm{aniso}}^* = 0$, attained e.g.\ when $B = 0$), anisotropic tuning ($\kappa_Q > 1$) may increase (in the worst case) the cumulative state energy at every horizon, starting at $N = 1$ ($\Phi_{\mathrm{aniso}}^* = 1.125$ for $\kappa_Q = 10$, already attained in dimension $n = 2$), and gradually approaches a horizontal asymptote as $N$ grows.

\begin{figure}[t]
    \centering
    \includegraphics[width=0.92\linewidth]{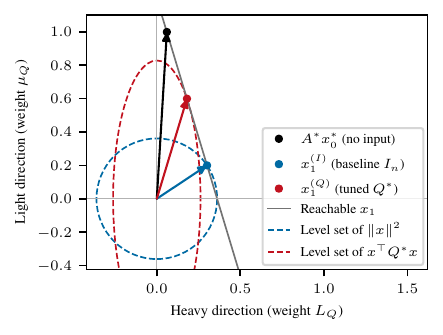}
    \caption{First control step on the reconstructed worst-case plant ($\kappa_Q = 10$, $\mu_Q = 1$, $N = 8$). Gray line: states $x_1 = A^* x_0^* + B^* u_0$ reachable from the open-loop state $A^* x_0^*$ (black). The baseline controller ($Q_0 = I_n$, blue) selects a state nearly tangent to a Euclidean circle, whereas the tuned controller ($Q^* = \diag(L_Q, \mu_Q)$, red) selects a state nearly tangent to a level set of $x^\top Q^* x$, tripling $\|x_1\|^2$.}
    \label{fig:aniso_mechanism}
\end{figure}

Reconstructing the worst-case plant from the SDP reveals the geometric mechanism behind this increase (Fig.~\ref{fig:aniso_mechanism}). Consider a plant with a single actuator ($m = 1$, $\|B^*\|_2 = L_B$) that acts only at the first step on a two-dimensional subspace where $Q^* = S^* = \diag(L_Q, \mu_Q)$, after which $A^*$ ($\|A^*\|_2 = 1$) shifts the state $x_1$ unchanged along a block shift (Definition~\ref{def:delay_line}, width $d = 2$ and $L_A = 1$) for the remaining $N - 1$ steps. At step $t = 0$, the control input $u_0$ moves $x_1$ along the one-dimensional line $A^* x_0^* + \operatorname{span}\{B^*\}$ (gray line in Fig.~\ref{fig:aniso_mechanism}). Since the actuator acts only at $t = 0$, the remaining $N - 1$ steps keep $\|x_t\| = \|x_1\|$. Minimizing the baseline cost $N \|x_1\|^2 + r u_0^2$ along the reachable line places $x_1^{(I)}$ close to the point where the line is tangent to a Euclidean circle (dashed blue), apart from the small control cost $r u_0^2$. Minimizing the weighted cost $N x_1^\top Q^* x_1 + r u_0^2$ instead places $x_1^{(Q)}$ close to the tangency point with a level set of $x^\top Q^* x$ (dashed red ellipse). This moves the state away from the heavily weighted direction ($L_Q$) toward the lightly weighted direction ($\mu_Q$), which increases its Euclidean norm ($\|x_1^{(Q)}\|^2 \approx 3 \|x_1^{(I)}\|^2$ in Fig.~\ref{fig:aniso_mechanism}) at every step $t = 1, \dots, N$.

\subsubsection{PEP-Guided Analytical Bounds}
Using this shift plant, the next proposition gives two analytical bounds for general $1 \le \mu_Q \le L_Q$, $L_B$, and $R = r I_m$: a lower bound achieved by the shift plant, and an upper bound valid for all horizons $N$ (obtained without norm bounds on $A$ and $B$). The proof is in Appendix~\ref{app:aniso_proof}.

\begin{proposition}[Bounds on Anisotropic State Energy Inflation]
    \label{prop:aniso_bound}
    Let $N \ge 1$ and $1 \le \mu_Q \le L_Q$ with $L_Q > 1$. For all dimensions $n, m \ge 1$, all $A \in \R^{n \times n}$, $B \in \R^{n \times m}$, $Q, S \in \Scal_{\mu_Q, L_Q}$, $R \succ 0$, and initial states $x_0 \in \R^n$, the optimal trajectories $(x^{(I)}, u^{(I)})$ under $(I_n, R, I_n)$ and $(x^{(Q)}, u^{(Q)})$ under $(Q, R, S)$ satisfy the upper bound:
    \begin{equation}
        \label{eq:aniso_asymptotic_bound}
        \sum_{t=1}^N \big(\|x_{t}^{(Q)}\|^2 - \|x_{t}^{(I)}\|^2\big) \le \frac{(L_Q - \mu_Q)^2}{4(\mu_Q L_Q - 1)} \sum_{t=1}^N \|x_{t}^{(I)}\|^2.
    \end{equation}
    Moreover, for any $1 \le \mu_Q \le L_Q$ ($L_Q > 1$), $L_B > 0$, and $r > 0$, there exists a single-input ($m = 1$) block-shift plant $(A^*, B^*) \in \Lcal_1 \times \Lcal_{L_B}$ of dimension $n = 2N$ (with $R = r I_m$) that achieves the relative increase~\eqref{eq:aniso_metric}:
    \begin{equation}
        \label{eq:aniso_delay_curve}
        \Phi_{\mathrm{aniso}}^{\mathrm{shift}}(N) = \frac{(L_Q - \mu_Q)^2}{4\big(\mu_Q L_Q - 1 + \tfrac{r}{N L_B^2}(\mu_Q + L_Q - 2)\big)}.
    \end{equation}
    When $\mu_Q = L_B = r = 1$, this simplifies to $\frac{\kappa_Q - 1}{4}\frac{N}{N+1}$. In general, \eqref{eq:aniso_delay_curve} is exact at $N = 1$ and converges to the upper bound in~\eqref{eq:aniso_asymptotic_bound} as $N \to \infty$.
\end{proposition}

Comparing Proposition~\ref{prop:aniso_bound} with the SDP values in Fig.~\ref{fig:aniso_vs_N} leads to three observations:
\begin{enumerate}[wide]
    \item \emph{Role of $\mu_Q$ and $L_Q$:} The upper bound~\eqref{eq:aniso_asymptotic_bound} is zero if and only if $\mu_Q = L_Q$ (isotropic weights). For $\mu_Q = 1$, it reduces to $(\kappa_Q - 1)/4$. For $\mu_Q > 1$, it is strictly smaller because a larger $\mu_Q$ also penalizes the lighter direction. For example, at $\mu_Q = 2, L_Q = 10$ ($\kappa_Q = 5$), the SDP value grows from $0.552$ at $N = 1$ to $0.792$ at $N = 8$, and approaches $0.842$ instead of $1$.
    \item \emph{Gap at small $N$:} Because~\eqref{eq:aniso_asymptotic_bound} drops $\|A\|_2 \le 1$ and $\|B\|_2 \le L_B$, it ignores the input cost $r \|u_0^{(Q)} - u_0^{(I)}\|^2 \ge (r/L_B^2)\|x_1^{(Q)} - x_1^{(I)}\|^2$ at $t = 0$. This makes~\eqref{eq:aniso_asymptotic_bound} loose for small $N$ (for instance, by a factor of $2$ at $N = 1$ when $\mu_Q = L_B = r = 1$).
    \item \emph{Accuracy of the shift plant:} For $N \ge 2$, the exact SDP bound is slightly above~\eqref{eq:aniso_delay_curve} (by at most $0.05$ in Fig.~\ref{fig:aniso_vs_N}). Adding the constraint $Q = S$ gives the exact same SDP values (to $10^{-5}$) for all tested $N \le 16$ and $\kappa_Q \in \{2, 5, 10\}$. This shows that the small gap comes from multi-step control, not from allowing $Q \neq S$.
\end{enumerate}

\subsection{Sensitivity of the Control Law to the Horizon}
\label{subsec:app_horizon}

Problem \hyperref[P4]{(P4)} compares the first inputs obtained with two prediction horizons on the same plant. In receding-horizon control~\cite{mayne2000constrained, rawlings2017model}, only the first input $u_0^{(N)}=K_0^{(N)}x_0$ is applied, while longer horizons generally require more computation~\cite{wang2010fast}. Prior plant-dependent results bound receding-horizon cost suboptimality~\cite{grune2008infinite, shi2026suboptimality}, sensitivity to distant perturbations~\cite{na2020exponential}, or finite- versus infinite-horizon gain differences~\cite{zhang2023revisiting}. Using Corollary~\ref{cor:coupled_sdp}, we quantify the worst-case difference between $u_0^{(N)}$ and $u_0^{(M)}$ over a class of plants.

\subsubsection{Numerical PEP Results}
Specifically, we consider a plant $(A, B) \in \Lcal_{L_A} \times \Lcal_{L_B}$ with unit isotropic weights $Q = I_n$, $R = I_m$, and $S = I_n$ (Theorem~\ref{thm:horizon} below includes general isotropic weights $q I_n, r I_m, s I_n$). We couple two KKT trajectories starting from the same initial state $x_0$ ($\|x_0\|^2 \le 1$) on the same matrices $(A, B)$: one over horizon $N$, $(\bm{x}^{(N)}, \bm{u}^{(N)}, \bm{p}^{(N)})$, and one over horizon $M > N$, $(\bm{x}^{(M)}, \bm{u}^{(M)}, \bm{p}^{(M)})$. We measure the difference between the two applied first-step control actions:
\begin{equation}
    \label{eq:horizon_metrics}
    \Phi_{\mathrm{horizon}} := \|u_0^{(N)} - u_0^{(M)}\|^2.
\end{equation}
Since $u_0^{(H)} = K_0^{(H)} x_0$ for $H \in \{N, M\}$ and $\|x_0\| \le 1$, maximizing $\Phi_{\mathrm{horizon}}$ computes the exact worst-case gain difference $\sup_{A, B} \|K_0^{(N)} - K_0^{(M)}\|_2^2$. (By contrast, a relative error $\|u_0^{(N)} - u_0^{(M)}\|/\|u_0^{(M)}\|$ is unbounded over $\Lcal_{L_A} \times \Lcal_{L_B}$ since $u_0^{(M)}$ can vanish along directions where $u_0^{(N)} \neq 0$.) The criterion~\eqref{eq:horizon_metrics} is linear in $G_{\mathrm{u}}$, and the SDP from Corollary~\ref{cor:coupled_sdp} involves $O(M)$ sequence vectors.

\begin{figure}[t]
    \centering
    \includegraphics[width=0.92\linewidth]{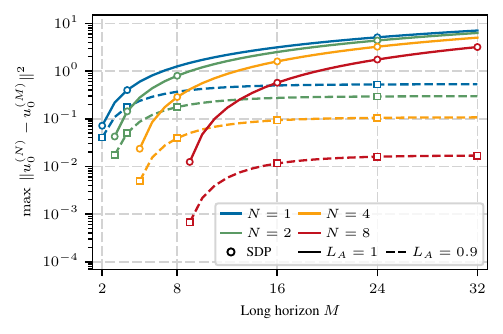}
    \caption{Worst-case change of the first input $\Phi_{\mathrm{horizon}}$ between horizons $N$ and $M > N$ on the same plant ($A \in \Lcal_{L_A}$, $B \in \Lcal_1$, $Q = R = S = I$): SDP values (markers) and closed form $\varphi(N, M)$ of~\eqref{eq:horizon_closed_form} (lines).}
    \label{fig:horizon_u0}
\end{figure}

We first solve the SDP numerically to maximize $\Phi_{\mathrm{horizon}}$ for $L_A \in \{0.9, 1.0\}$ and $L_B = 1$ across horizons $N \in \{1, 2, 3, 4, 6, 8\}$ and $M \in [N+1, 32]$. Fig.~\ref{fig:horizon_u0} (markers) displays the resulting worst-case bounds. While the difference decays with $N$ when the plant is strictly contractive ($L_A = 0.9$), it grows without bound as $M$ increases when $L_A = 1$ (reaching $\Phi_{\mathrm{horizon}} = 1.595$ at $N = 4, M = 16$, nearly six times larger than the worst scalar plant with $n = 1$, which yields $0.27$).

\subsubsection{PEP-Guided Closed-Form Bound}
To uncover the mechanism behind this growth, we extract the worst-case realization $(A^*, B^*)$ from the optimal Gram matrices of the SDP (Section~\ref{subsec:gram_sdp}). Across all tested pairs $(N, M)$, factoring $(G_{\mathrm{x}}^*, G_{\mathrm{u}}^*)$ produces a single-input ($m = 1$) plant of dimension $n = M + 1$ whose open-loop trajectory $\{ (A^*)^t x_0^* \}_{t=0}^{M}$ consists of $M + 1$ mutually orthogonal vectors of norm $L_A^t$, with $B^*$ aligned along $A^* x_0^*$. Writing this plant in the orthonormal basis formed by those trajectory directions yields the canonical nilpotent scaled shift form (Definition~\ref{def:delay_line}):
\begin{equation}
    \label{eq:delay_line_plant}
    A^* e_j = L_A e_{j+1}\;(j \le M),\; A^* e_{M+1} = 0,\; B^* = b e_2,
\end{equation}
with initial state $x_0^* = e_1$ and an intermediate actuator norm $b = \|B^*\|_2 < 1$ (for instance, $b = 0.19$ at $N = 4, M = 16, L_A = 1$).

Inspecting~\eqref{eq:delay_line_plant} explains how the two controllers are driven apart. At $t = 0$, the state transitions to $x_1 = (L_A + b u_0) e_2$. For all subsequent steps $t \ge 1$, the state shifts along the orthogonal coordinates $e_3 \to \dots \to e_{M+1}$, while $B^* = b\, e_2$ acts only on $e_2$. By the same orthogonality argument as in Lemma~\ref{lem:shift_chain}, the optimal inputs for $t \ge 1$ are $u_{t} = 0$, and for general isotropic weights $Q = q I_n$, $R = r I_m$, $S = s I_n$ ($q, r > 0$, $s \ge 0$), any state $\alpha e_2$ at $t = 1$ accumulates the open-loop cost over the remaining $H$ steps ($H \in \{N, M\}$):
\begin{align*}
    c_H(L_A, s/q)                            & := \sum_{j=0}^{H-2} L_A^{2j} + \frac{s}{q} L_A^{2(H-1)}, \\
    (\alpha e_2)^\top P_1^{(H)} (\alpha e_2) & = q\, c_H(L_A, s/q)\, \alpha^2
\end{align*}
for $H \ge 2$ (and $c_1(L_A, s/q) := s/q$). Writing $c_H := c_H(L_A, s/q)$ for brevity, minimizing $r\|u_0\|^2 + q\, c_H (L_A + b u_0)^2$ over $u_0$ yields $u_0^{(H)} = -\frac{q}{r} b L_A c_H / (1 + \frac{q}{r} b^2 c_H)$, and hence the squared input difference:
\begin{equation}
    \label{eq:delay_line_diff}
    \big(u_0^{(N)} - u_0^{(M)}\big)^2 = \frac{q}{r} \frac{L_A^2\, \tau\, (c_M - c_N)^2}{(1 + \tau\, c_M)^2 (1 + \tau\, c_N)^2},
\end{equation}
where $\tau := \frac{q}{r} b^2 = \frac{q}{r} \|B^*\|_2^2$. Optimizing~\eqref{eq:delay_line_diff} over $\tau \ge 0$ reproduces the exact numerical SDP markers in Fig.~\ref{fig:horizon_u0} (solid and dashed curves) to a relative accuracy below $2 \times 10^{-6}$. Guided by this finding, we prove that~\eqref{eq:delay_line_plant} achieves the exact global worst-case bound over all dimensions $(n, m)$.

\begin{theorem}[Exact Worst-Case Sensitivity of the Receding-Horizon Law]
    \label{thm:horizon}
    Let $1 \le N < M$, $L_A > 0$, and isotropic weights $Q = q I_n$, $R = r I_m$, $S = s I_n$ with $q, r > 0$ and $0 < s \le q$ (or $s = 0$ if $N \ge 2$). For fixed $(L_A, q, r, s)$, set $c_H := c_H(L_A, s/q)$ as above (with $c_1 := s/q$) and define:
    \begin{equation}
        \label{eq:horizon_closed_form}
        \varphi(N, M) := \frac{q}{r} \max_{\tau \ge 0} \frac{L_A^2\, \tau\, (c_M - c_N)^2}{(1 + \tau\, c_M)^2 (1 + \tau\, c_N)^2},
    \end{equation}
    which is uniquely attained at
    \[
        \tau^\star = \frac{\sqrt{(c_M + c_N)^2 + 12 c_M c_N} - (c_M + c_N)}{6 c_M c_N} < \frac{1}{3 c_N}.
    \]
    Then the initial inputs of the horizon-$N$ and horizon-$M$ LQR problems satisfy:
    \begin{equation}
        \label{eq:horizon_bound_thm}
        \sup_{\substack{n, m \ge 1,\; x_0 \neq 0 \\ A \in \Lcal_{L_A},\; B \in \R^{n \times m}}} \frac{\|u_0^{(N)} - u_0^{(M)}\|^2}{\|x_0\|^2} = \varphi(N, M).
    \end{equation}
    Moreover, if $L_B \ge \sqrt{(r/q)\,\tau^\star}$ (in particular whenever $L_B \ge \sqrt{r / (3 q c_N)}$, or $L_B \ge 1/\sqrt{3}$ when $q = r = s$), the bound~\eqref{eq:horizon_bound_thm} is tight over $A \in \Lcal_{L_A}$ and $B \in \Lcal_{L_B}$, and is attained by the scaled shift realization~\eqref{eq:delay_line_plant} of dimension $n = M + 1$ and $m = 1$ with $b = \sqrt{(r/q)\,\tau^\star}$.
\end{theorem}
\begin{proof}
    Tightness follows directly from~\eqref{eq:delay_line_diff} at $b = \sqrt{(r/q)\,\tau^\star} \le L_B$. The upper bound relies on the Loewner ratio bound $P_1^{(N)} \preceq P_1^{(M)} \preceq (c_M/c_N) P_1^{(N)}$ (Lemma~\ref{lem:horizon_mono}, building on classical Riccati monotonicity and contraction~\cite{bitmead1985monotonicity, bougerol1993kalman}) and an exact S-procedure certificate~\cite{polik2007survey}; the complete proof is given in Appendix~\ref{app:horizon_proof}.
\end{proof}

The zero tail $A^* e_{M+1} = 0$ in~\eqref{eq:delay_line_plant} is not needed: replacing it with the cyclic shift $A^* e_M = L_A e_1$ ($B^* = b e_1$, $x_0^* = e_M$) yields a normal, controllable plant of dimension $n = M$ that attains the exact same bound $\varphi(N, M)$. Thus, worst-case horizon sensitivity arises from the shift structure rather than non-normality. For smaller actuators ($L_B < \sqrt{(r/q)\,\tau^\star}$), SDP tests suggest the bound equals~\eqref{eq:horizon_closed_form} maximized over $\tau \in [0, (q/r) L_B^2]$ (at $b = L_B$), though proving this remains open. When $s > q$, the cost-to-go matrices $P_1^{(H)}$ are no longer monotone in $H$ (for example, $P_1^{(1)} = s I_n \succ q I_n = P_1^{(2)}$ when $A = 0$), so Lemma~\ref{lem:horizon_mono} does not apply and worst-case sensitivity can exceed $\varphi(N, M)$.

Theorem~\ref{thm:horizon} shows that worst-case horizon sensitivity depends only on $c_N$ and $c_M$, explaining the two regimes in Fig.~\ref{fig:horizon_u0} (where $q = r = s = 1$). When $L_A = 1$, $c_N = N$ and $c_M = M$; for $M \gg N$, $\tau^\star \approx 1/M$ and $\varphi(N, M) \approx M/4$ (so the norm difference grows as $\sqrt{M}/2$). This occurs because no fixed horizon works uniformly over $\Lcal_1$: as $M$ grows, the worst-case plant uses more states and a weaker actuator $O(1/\sqrt{M})$. On any fixed stabilizable and detectable plant, $K_0^{(N)}$ still converges as $N \to \infty$ with standard turnpike behavior~\cite{grune2018turnpike} (and $S = P_{\mathrm{DARE}}$ makes $K_0^{(N)}$ independent of $N$). Over the whole class $\Lcal_1$ with $S = I_n$, however, no fixed horizon $N$ suffices, matching the requirement that horizons exceed the controllability index~\cite{shi2026suboptimality}.

In contrast, for a strictly contractive plant ($L_A < 1$), open-loop decay limits how much distant steps matter: $c_M \to c_\infty := (1 - L_A^2)^{-1}$ and $c_\infty - c_N = L_A^{2N} c_\infty$. Substituting into~\eqref{eq:horizon_closed_form} yields $\tau^\star \approx (3 c_\infty)^{-1}$ and $\varphi(N, \infty) \approx \frac{27}{256} c_\infty L_A^{4N+2}$ for large $N$, so $\|u_0^{(N)} - u_0^{(\infty)}\|$ decays geometrically at rate $L_A^{2N}$, explaining the plateaus in Fig.~\ref{fig:horizon_u0}. Finally, Theorem~\ref{thm:horizon} also holds for open-loop unstable plants ($L_A > 1$), where $c_M$ and $\varphi(N, M)$ grow exponentially with $M$.

\section[Discussion and Conclusion]{Discussion and Conclusion}
\label{sec:conclusion}

This paper shows how to compute exact worst-case bounds for finite-horizon LQR over entire classes of plants and weights without fixing the state or input dimensions. Replacing the Riccati recursion with the linear KKT conditions turns this nonconvex problem into a single convex SDP, giving a two-stage workflow: solving the SDP at a fixed horizon returns the exact bound and an explicit worst-case plant, which can then guide general analytical proofs.

Our four examples show how scalar and infinite-horizon intuition can fail in higher dimensions: optimal LQR can amplify $\|x_1\|$ above $\|x_0\|$ on contractive plants, anisotropic weight increases can raise cumulative state energy, and short receding horizons can differ substantially from longer ones when $L_A \ge 1$ as the worst-case dimension grows.

Across our four examples, the worst-case plants share two common structures: \emph{scaled shift operators} (Definition~\ref{def:delay_line}), which transport the state away from the actuator after the first step (only Section~\ref{subsec:app_inflation} requires a non-normal plant; normal cyclic shifts suffice in Sections~\ref{subsec:app_tuning_paradox} and~\ref{subsec:app_horizon}), and \emph{intermediate weak actuators}, which are strong enough to drive oscillations or horizon sensitivity yet too weak to damp them rapidly. Thus, poor transient behavior often arises from shift transport and weak actuation directions rather than unstable poles or overly strong actuators.

Our framework has two main limitations that suggest open directions. First, exactness relies on free dimensions and orthogonal invariance of the operator classes. Fixing the state dimension, imposing sparsity, or fixing non-isotropic matrices breaks this invariance and introduces nonconvex rank constraints, which require new operator interpolation results~\cite{bousselmi2025convex} or rank-constrained PEP methods~\cite{dasgupta2024branch}. Developing interpolation conditions for more specific system classes (such as Schur-stable, passive, or structured plants) is also a promising direction for incorporating additional prior knowledge. Second, linearity of the KKT system holds for unconstrained, noise-free, full-state LQR. Extending the approach to constrained MPC~\cite{mayne2000constrained, mayne2005robust} requires handling complementarity conditions, while extensions to stochastic output-feedback control~\cite{wonham1968separation} require incorporating state estimation and stochastic dynamics. More broadly, bringing PEP into control provides a systematic link between exact numerical worst-case analysis and analytical proofs for finite-horizon control.

\appendix

\subsection{Proof of Lemma~\ref{lem:shift_chain} and Theorem~\ref{thm:first_step_amplification}}
\label{app:inflation_proof}

\begin{proof}[Proof of Lemma~\ref{lem:shift_chain}]
    Starting from $x_1 = \alpha w + \beta v_{\ker} \in \Vcal$ at $t = 1$, the uncontrolled state at step $t \in \{2, \dots, N\}$ is $A^{t-1} x_1 = \alpha L_A^{t-1} e_{t+1}$ for $2 \le t \le N - 1$ and $A^{N-1} x_1 = \alpha L_A^{N-1} e_1$. Any control sequence $\{u_j\}_{j=1}^{N-1}$ injects $B u_j \in \Vcal$ at step $j+1$, so at step $t \in \{2, \dots, N\}$ the forced terms lie in $\Vcal$ (for $t = 2$) or $\Vcal \oplus \operatorname{span}\{e_3, \dots, e_t\}$ (for $t \ge 3$), strictly behind $A^{t-1} x_1$. Since $\Vcal, \operatorname{span}\{e_3\}, \dots, \operatorname{span}\{e_N\}, \operatorname{span}\{e_1\}$ are mutually orthogonal, the forced terms are orthogonal to $A^{t-1} x_1$ at every step $t \in \{2, \dots, N\}$. Thus, the cost from $t = 1$ to $N$ equals the uncontrolled cost $q(\alpha^2 + \beta^2) + q \alpha^2 \sum_{j=1}^{N-2} L_A^{2j} + s \alpha^2 L_A^{2(N-1)} = q(c_N \alpha^2 + \beta^2)$ plus a nonnegative quadratic function of $\{u_j\}_{j=1}^{N-1}$, uniquely minimized by $u_1^* = \dots = u_{N-1}^* = 0$.
\end{proof}

\begin{proof}[Proof of Theorem~\ref{thm:first_step_amplification}]
    By homogeneity in $x_0$, assume without loss of generality that $\|x_0\| = 1$. By Remark~\ref{rem:weight_scaling}, dividing~\eqref{eq:lqr_primal} by $q > 0$ and rescaling $\tilde{u}_t = \sqrt{r/q}\, u_t$, $\tilde{B} = \sqrt{q/r}\, B$ reduces the weights to $Q = I_n$, $R = I_m$, and $S = (s/q) I_n \succeq 0$, with $\tilde{B} \in \Lcal_{\tilde{L}_B}$ ($\tilde{L}_B = L_B\sqrt{q/r}$) and the state trajectory unchanged. To simplify notation, we write $B$ and $L_B$ for $\tilde{B}$ and $\tilde{L}_B$ below.

    \emph{Upper bound.} For $N = 1$, $P_1 = (s/q) I_n$, so $x_1 = (I_n + (s/q) B B^\top)^{-1} A x_0$ satisfies $\|x_1\|^2 \le \|A x_0\|^2 \le L_A^2$. Assume now $N \ge 2$, and abbreviate $c_N := c_N(L_A, s/q)$. Let $P_1$ be the cost-to-go matrix at step $t = 1$, so that $p_1 = P_1 x_1$ and $z^\top P_1 z$ is the optimal cost-to-go from step $t = 1$ to $N$ starting at $z \in \R^n$. Since $Q = I_n$, $S = (s/q) I_n \succeq 0$, and $R = I_m \succ 0$, any trajectory starting at $z$ pays at least $\|z\|^2$ at step $t = 1$, so $z^\top P_1 z \ge \|z\|^2$. On the other hand, choosing zero inputs $u_1 = \dots = u_{N-1} = 0$ gives $z^\top P_1 z \le \sum_{j=0}^{N-2} \|A^j z\|^2 + \frac{s}{q}\|A^{N-1} z\|^2 \le c_N \|z\|^2$. Therefore, $I_n \preceq P_1 \preceq c_N I_n$. This implies $(p_1 - x_1)^\top (c_N x_1 - p_1) \ge 0$, which rewrites as
    \begin{equation*}
        x_1^\top p_1 \ge \frac{c_N}{c_N + 1}\|x_1\|^2 + \frac{1}{c_N + 1}\|p_1\|^2.
    \end{equation*}
    From the KKT conditions at $t = 0$ with $R = I_m$, we have $u_0 = -B^\top p_1$ and $x_1 = A x_0 + B u_0 = A x_0 - B B^\top p_1$. Adding $\frac{L_B^2}{2} p_1$ to both sides gives
    \begin{equation*}
        x_1 + \frac{L_B^2}{2} p_1 = A x_0 + \Big(\frac{L_B^2}{2} I_n - B B^\top\Big) p_1.
    \end{equation*}
    Since $\|B\|_2 \le L_B$, we have $0 \preceq B B^\top \preceq L_B^2 I_n$, so $\|\frac{L_B^2}{2} I_n - B B^\top\|_2 \le \frac{L_B^2}{2}$. Taking norms and using $\|A x_0\| \le L_A$ gives
    \begin{equation*}
        \Big\|x_1 + \frac{L_B^2}{2} p_1\Big\| \le \|A x_0\| + \frac{L_B^2}{2}\|p_1\| \le L_A + \frac{L_B^2}{2}\|p_1\|.
    \end{equation*}
    Squaring both sides and canceling $\frac{L_B^4}{4}\|p_1\|^2$ gives $\|x_1\|^2 + L_B^2 x_1^\top p_1 \le L_A^2 + L_B^2 L_A \|p_1\|$. Substituting the lower bound on $x_1^\top p_1$ and completing the square in $\|p_1\|$, we obtain
    \begin{align*}
        \frac{L_B^2 c_N + c_N + 1}{c_N + 1}\|x_1\|^2 & \le L_A^2 + L_B^2 L_A \|p_1\| - \frac{L_B^2}{c_N + 1}\|p_1\|^2 \\
                                                     & \le \Big(1 + \frac{L_B^2(c_N + 1)}{4}\Big) L_A^2               \\
                                                     & = \frac{L_B^2(c_N + 1) + 4}{4} L_A^2,
    \end{align*}
    where the second inequality holds with equality at $\|p_1\| = \frac{c_N + 1}{2} L_A$. Dividing both sides by $\frac{L_B^2 c_N + c_N + 1}{c_N + 1}$ gives the upper bound in Theorem~\ref{thm:first_step_amplification} (in the rescaled $L_B$, which equals $\sqrt{q/r}\, L_B$ in the original parameters).

    \emph{Tightness.} For $N = 1$ or $(N = 2, s = 0)$ (where $c_2 = 1$ and the bound equals $L_A^2$), setting $A^* = [L_A]$, $B^* = [0]$, and $x_0^* = 1$ gives $u_0^* = 0$ and $\|x_1^*\|^2 = L_A^2$.

    In all remaining cases ($N \ge 2$ and $c_N > 1$), consider the single-input ($m = 1$) kernel-shift realization of Lemma~\ref{lem:shift_chain} with dimension $n = N + 1$ and initial state $x_0^* = e_1$. We choose a vector $B^* = b \in \Vcal$ of norm $L_B$ and a vector $A^* e_1 \in \Vcal$ of norm $L_A$ so that every inequality in the upper bound holds with equality. (Since $A^*$ maps the orthonormal basis of Lemma~\ref{lem:shift_chain} to mutually orthogonal vectors of norm $L_A$ or $0$, any $A^* e_1 \in \Vcal$ of norm $L_A$ gives $\|A^*\|_2 = L_A$.)

    For any such choice of $A^* e_1$ and $b$, Lemma~\ref{lem:shift_chain} shows that the optimal inputs for $t \ge 1$ are zero, $w^\top P_1 w = c_N$, and $v_{\ker}^\top P_1 v_{\ker} = 1$. Since $I_{N+1} \preceq P_1 \preceq c_N I_{N+1}$, this forces $P_1 w = c_N w$ and $P_1 v_{\ker} = v_{\ker}$, independently of $A^* e_1$ and $b$. In particular, $p_1 = P_1 x_1 \in \Vcal$ and $(p_1 - x_1)^\top (c_N x_1 - p_1) = 0$ hold automatically for every $x_1 \in \Vcal$.

    Next, consider the ratio
    \begin{equation*}
        \frac{\|p_1\|}{\|x_1 + \frac{L_B^2}{2} p_1\| - \frac{L_B^2}{2}\|p_1\|}
    \end{equation*}
    as $x_1$ varies over unit vectors in $\Vcal$. The denominator is always positive since $\|x_1 + \frac{L_B^2}{2} p_1\|^2 - \frac{L_B^4}{4}\|p_1\|^2 = \|x_1\|^2 + L_B^2 x_1^\top p_1 > 0$. At $x_1 = v_{\ker}$ ($p_1 = v_{\ker}$) the ratio equals $1$, and at $x_1 = w$ ($p_1 = c_N w$) it equals $c_N$. Since $1 < \frac{c_N + 1}{2} < c_N$, by continuity there is a nonzero vector $x_1 \in \Vcal$ where this ratio equals $\frac{c_N + 1}{2}$. Scaling $x_1$ so that $\|x_1 + \frac{L_B^2}{2} p_1\| - \frac{L_B^2}{2}\|p_1\| = L_A$ then gives $\|p_1\| = \frac{c_N + 1}{2} L_A$.

    Now let $\theta$ be the angle between $p_1$ and $2x_1 + L_B^2 p_1$; since $p_1^\top(2x_1 + L_B^2 p_1) = 2 x_1^\top p_1 + L_B^2 \|p_1\|^2 > 0$, we have $\theta \in [0, \pi/2)$ and their angle bisector is nonzero. Pick a unit vector $\hat{b} \in \Vcal$ perpendicular to their angle bisector, and set $b := L_B \hat{b}$ ($\|b\| = L_B$), so $\hat{b}$ makes angles $\frac{\pi + \theta}{2}$ and $\frac{\pi - \theta}{2}$ with $p_1$ and $2x_1 + L_B^2 p_1$. Using $\cos(\frac{\pi + \theta}{2})\cos(\frac{\pi - \theta}{2}) = -\sin^2(\frac{\theta}{2}) = \frac{\cos\theta - 1}{2}$, we get
    \begin{align*}
         & (b^\top p_1)\big(b^\top(2x_1 + L_B^2 p_1)\big)                                              \\
         & \qquad = \frac{L_B^2}{2}\big(p_1^\top(2x_1 + L_B^2 p_1) - \|p_1\|\|2x_1 + L_B^2 p_1\|\big).
    \end{align*}
    Expanding $\|x_1 + (b^\top p_1) b\|^2 = \|x_1\|^2 + (b^\top p_1)\big(b^\top(2x_1 + L_B^2 p_1)\big)$ and plugging in this identity gives
    \begin{align*}
        \|x_1 + (b^\top p_1) b\|^2 & = \|x_1\|^2 + L_B^2 x_1^\top p_1 + \frac{L_B^4}{2}\|p_1\|^2                           \\
                                   & \qquad \qquad - \frac{L_B^2}{2}\|p_1\|\|2x_1 + L_B^2 p_1\|                            \\
                                   & = \Big(\Big\|x_1 + \frac{L_B^2}{2} p_1\Big\| - \frac{L_B^2}{2}\|p_1\|\Big)^2 = L_A^2.
    \end{align*}
    Setting $B^* = b$ and $A^* e_1 = x_1 + (b^\top p_1) b \in \Vcal$ thus gives $\|A^* e_1\| = L_A$ and $\|B^*\|_2 = L_B$. With $u_0^* = -b^\top p_1$, the KKT conditions $A^* e_1 + B^* u_0^* = x_1$ and $u_0^* + (B^*)^\top p_1 = 0$ hold, so $x_1$ is the unique optimal state $x_1^*$ at step $t = 1$. Because $(p_1 - x_1)^\top(c_N x_1 - p_1) = 0$, $\|x_1 + \frac{L_B^2}{2} p_1\| = L_A + \frac{L_B^2}{2}\|p_1\|$, and $\|p_1\| = \frac{c_N + 1}{2} L_A$, every inequality in the upper bound holds with equality, attaining the bound of Theorem~\ref{thm:first_step_amplification} (and rescaling $B^*$ back by $\sqrt{r/q}$ gives $\|B^*\|_2 = L_B$ in the original coordinates).
\end{proof}

\subsection{Proof of Proposition~\ref{prop:aniso_bound}}
\label{app:aniso_proof}
\begin{proof}
    \emph{Upper bound~\eqref{eq:aniso_asymptotic_bound}.}
    Let $y_{Q,t} := Q x_{t}^{(Q)}$ for $1 \le t \le N - 1$ and $y_{Q,N} := S x_N^{(Q)}$. Since both trajectories start from the same $x_0$, the differences $\Delta x_{t} := x_{t}^{(Q)} - x_{t}^{(I)}$, $\Delta u_{t} := u_{t}^{(Q)} - u_{t}^{(I)}$, and $\Delta p_{t} := p_{t}^{(Q)} - p_{t}^{(I)}$ satisfy $\Delta x_0 = 0$, $\Delta x_{t+1} = A \Delta x_{t} + B \Delta u_{t}$, $y_{Q,t} - x_{t}^{(I)} = \Delta p_{t} - A^\top \Delta p_{t+1}$ (with $y_{Q,N} - x_N^{(I)} = \Delta p_N$), and $B^\top \Delta p_{t+1} = -R\Delta u_{t}$ by~\eqref{eq:kkt_system}. Summing over $t = 1, \dots, N$ gives
    \begin{align}
         & \sum_{t=1}^N (y_{Q,t} - x_{t}^{(I)})^\top \Delta x_{t} = \sum_{t=0}^{N-1} \Delta p_{t+1}^\top (\Delta x_{t+1} - A \Delta x_{t}) \nonumber            \\
         & \quad = \sum_{t=0}^{N-1} (B^\top \Delta p_{t+1})^\top \Delta u_{t} = -\sum_{t=0}^{N-1} \Delta u_t^\top R \Delta u_t \le 0. \label{eq:aniso_kkt_orth}
    \end{align}

    Let $c := \frac{\mu_Q + L_Q}{2} > 1$ and $\delta := \frac{L_Q - \mu_Q}{2} \ge 0$ be the center and radius of $[\mu_Q, L_Q]$, so $c^2 - \delta^2 = \mu_Q L_Q$. Since $Q, S \in \Scal_{\mu_Q, L_Q}$, we have $\|Q - c I_n\|_2 \le \delta$ and $\|S - c I_n\|_2 \le \delta$, hence $\|y_{Q,t} - c x_{t}^{(Q)}\| \le \delta \|x_{t}^{(Q)}\|$. Writing $y_{Q,t} - x_{t}^{(I)} = \Delta x_{t} + (c - 1) x_{t}^{(Q)} + (y_{Q,t} - c x_{t}^{(Q)})$, using $2(x_{t}^{(Q)})^\top \Delta x_{t} = \|x_{t}^{(Q)}\|^2 + \|\Delta x_{t}\|^2 - \|x_{t}^{(I)}\|^2$ together with Cauchy--Schwarz $(y_{Q,t} - c x_{t}^{(Q)})^\top \Delta x_{t} \ge -\delta \|x_{t}^{(Q)}\| \|\Delta x_{t}\|$, and completing the square in $\|\Delta x_{t}\|$ gives
    \begin{align*}
        (y_{Q,t} - x_{t}^{(I)})^\top \Delta x_{t}
         & \ge \frac{c + 1}{2}\|\Delta x_{t}\|^2 - \delta \|x_{t}^{(Q)}\| \|\Delta x_{t}\|         \\
         & \qquad + \frac{c - 1}{2}\big(\|x_{t}^{(Q)}\|^2 - \|x_{t}^{(I)}\|^2\big)                 \\
         & \ge \frac{\mu_Q L_Q - 1}{2(c + 1)}\|x_{t}^{(Q)}\|^2 - \frac{c - 1}{2}\|x_{t}^{(I)}\|^2,
    \end{align*}
    where the last step uses $\frac{c - 1}{2} - \frac{\delta^2}{2(c + 1)} = \frac{c^2 - \delta^2 - 1}{2(c + 1)} = \frac{\mu_Q L_Q - 1}{2(c + 1)}$. Summing over $t = 1, \dots, N$ and applying~\eqref{eq:aniso_kkt_orth} gives $\sum_{t=1}^N \|x_{t}^{(Q)}\|^2 \le \frac{c^2 - 1}{\mu_Q L_Q - 1} \sum_{t=1}^N \|x_{t}^{(I)}\|^2$. Subtracting $\sum_{t=1}^N \|x_{t}^{(I)}\|^2$ and using $c^2 - \mu_Q L_Q = \delta^2 = \frac{(L_Q - \mu_Q)^2}{4}$ gives~\eqref{eq:aniso_asymptotic_bound}.

    \emph{Proof of~\eqref{eq:aniso_delay_curve}.}
    For $\mu_Q = L_Q$, setting $B^* = 0$ on the $n = 2N$ block-shift plant makes both trajectories coincide with zero input and achieves~\eqref{eq:aniso_delay_curve} $= 0$; assume now $1 \le \mu_Q < L_Q$. Decompose $\R^{2N} = \Vcal_1 \oplus \dots \oplus \Vcal_N$ into $N$ orthogonal copies of $\R^2$, let $A^*$ be the $N$-stage cyclic block shift of Definition~\ref{def:delay_line} (width $d = 2$, $L_A = 1$) mapping the canonical basis of $\Vcal_k$ onto that of $\Vcal_{k+1}$ (and $\Vcal_N$ onto $\Vcal_1$, preserving the basis of $D$ below; $A^* = I_2$ for $N = 1$), and set $Q^* = S^* = \diag(D, \dots, D)$ with $D := \diag(L_Q, \mu_Q)$, $x_0^* \in \Vcal_N$ (with $\|x_0^*\|$ free), and $B^* = b \in \Vcal_1$ ($\|b\| = L_B$). Then $A^* x_0^*, x_1 \in \Vcal_1$. By orthogonality of $\{\Vcal_k\}_{k=1}^N$, the optimal inputs for $t \ge 1$ are zero, so $\sum_{t=1}^N \|x_{t}\|^2 = N \|x_1\|^2$, $p_1^{(I)} = N x_1^{(I)}$, and $p_1^{(Q)} = N D x_1^{(Q)}$.

    At $t = 0$, the KKT equations on $\Vcal_1 \cong \R^2$ read $A^* x_0^* = x_1^{(I)} + \frac{N}{r}(b^\top x_1^{(I)}) b = x_1^{(Q)} + \frac{N}{r}(b^\top D x_1^{(Q)}) b$. Subtracting them gives $\Delta x_1 = -\frac{N}{r}\big(b^\top (D x_1^{(Q)} - x_1^{(I)})\big) b$. Assuming $\Delta x_1 \neq 0$ and taking $b = L_B \Delta x_1 / \|\Delta x_1\|$, this reduces to $\|\Delta x_1\|^2 = -\alpha(D x_1^{(Q)} - x_1^{(I)})^\top \Delta x_1$ with $\alpha := N L_B^2 / r$, or equivalently $(\tilde{D} x_1^{(Q)} - x_1^{(I)})^\top \Delta x_1 = 0$, where $\tilde{D} := \frac{\alpha D + I_2}{\alpha + 1} = \diag(\tilde{L}_Q, \tilde{\mu}_Q)$ with $\tilde{\mu}_Q := \frac{\alpha \mu_Q + 1}{\alpha + 1}$ and $\tilde{L}_Q := \frac{\alpha L_Q + 1}{\alpha + 1}$. Let $\tilde{c} := (\tilde{\mu}_Q + \tilde{L}_Q)/2 > 1$ and $\tilde{\delta} := (\tilde{L}_Q - \tilde{\mu}_Q)/2 > 0$, so that $\tilde{L}_Q = \tilde{c} + \tilde{\delta}$ and $\tilde{\mu}_Q = \tilde{c} - \tilde{\delta}$. Since $\tilde{\mu}_Q \ge 1$ and $\tilde{c} > 1$, we define $w_1 := \sqrt{\tilde{\mu}_Q \tilde{c} - 1} > 0$ and $w_2 := \sqrt{\tilde{L}_Q \tilde{c} - 1} > 0$. Setting in $\Vcal_1 \cong \R^2$
    \begin{equation*}
        x_1^{(Q)} = (\tilde{c} + 1) \begin{bmatrix} w_1 \\ w_2 \end{bmatrix}, \qquad
        x_1^{(I)} = \begin{bmatrix} (\tilde{L}_Q + 1) w_1 \\ (\tilde{\mu}_Q + 1) w_2 \end{bmatrix},
    \end{equation*}
    we obtain directly
    \begin{equation*}
        \Delta x_1 = \tilde{\delta} \begin{bmatrix} -w_1 \\ w_2 \end{bmatrix} \neq 0, \qquad
        \tilde{D} x_1^{(Q)} - x_1^{(I)} = w_1 w_2 \begin{bmatrix} w_2 \\ w_1 \end{bmatrix},
    \end{equation*}
    which are orthogonal. Choosing $b = L_B \Delta x_1 / \|\Delta x_1\|$ and $A^* x_0^* = x_1^{(I)} + \frac{N}{r}(b^\top x_1^{(I)}) b$ satisfies both KKT equations. Direct expansion gives $\|x_1^{(Q)}\|^2 = 2(\tilde{c} + 1)^2 (\tilde{c}^2 - 1)$ and $\|x_1^{(I)}\|^2 = 2(\tilde{c} + 1)^2 (\tilde{\mu}_Q \tilde{L}_Q - 1)$, so the relative increase~\eqref{eq:aniso_metric} equals $\frac{\tilde{c}^2 - \tilde{\mu}_Q \tilde{L}_Q}{\tilde{\mu}_Q \tilde{L}_Q - 1} = \frac{(\tilde{L}_Q - \tilde{\mu}_Q)^2}{4(\tilde{\mu}_Q \tilde{L}_Q - 1)}$. Substituting $\tilde{\mu}_Q = \frac{\alpha \mu_Q + 1}{\alpha + 1}$ and $\tilde{L}_Q = \frac{\alpha L_Q + 1}{\alpha + 1}$ cancels $(\alpha + 1)^2$ and yields~\eqref{eq:aniso_delay_curve}.

    Finally, at $N = 1$ (so $\alpha = L_B^2 / r$), any plant with $B \in \Lcal_{L_B}$ and $R = r I_m$ satisfies $\|\Delta x_1\|^2 = \|B \Delta u_0\|^2 \le L_B^2 \|\Delta u_0\|^2$, so~\eqref{eq:aniso_kkt_orth} gives $(S x_1^{(Q)} - x_1^{(I)})^\top \Delta x_1 = -r\|\Delta u_0\|^2 \le -\frac{1}{\alpha}\|\Delta x_1\|^2$. Adding $\frac{1}{\alpha}\|\Delta x_1\|^2 = \frac{1}{\alpha}(x_1^{(Q)} - x_1^{(I)})^\top \Delta x_1$ to both sides and dividing by $\frac{\alpha + 1}{\alpha}$ yields $(\frac{\alpha S + I_n}{\alpha + 1} x_1^{(Q)} - x_1^{(I)})^\top \Delta x_1 \le 0$. Since $\frac{\alpha S + I_n}{\alpha + 1} \in \Scal_{\tilde{\mu}_Q, \tilde{L}_Q}$, repeating the proof of~\eqref{eq:aniso_asymptotic_bound} with $y_{Q,1} = \frac{\alpha S + I_n}{\alpha + 1} x_1^{(Q)}$ bounds the relative increase by $\frac{(\tilde{L}_Q - \tilde{\mu}_Q)^2}{4(\tilde{\mu}_Q \tilde{L}_Q - 1)}$, which simplifies as above to~\eqref{eq:aniso_delay_curve} at $N = 1$. Thus~\eqref{eq:aniso_delay_curve} is exact at $N = 1$, and clearly converges to~\eqref{eq:aniso_asymptotic_bound} as $N \to \infty$.
\end{proof}

\subsection{Proof of Theorem~\ref{thm:horizon}}
\label{app:horizon_proof}

By homogeneity in $x_0$, assume $\|x_0\| = 1$. By Remark~\ref{rem:weight_scaling}, rescaling $\tilde{u}_t = \sqrt{r/q}\, u_t$ and $\tilde{B} = \sqrt{q/r}\, B$ reduces $(q I_n, r I_m, s I_n)$ to $Q = I_n$, $R = I_m$, and $S = \bar{s} I_n$ with $\bar{s} := s/q \in [0, 1]$ (so $\|u_0^{(N)} - u_0^{(M)}\|^2 = (q/r)\|\tilde{u}_0^{(N)} - \tilde{u}_0^{(M)}\|^2$); we prove the unit-scaled bound ($q = r = 1$) below. Throughout, $A \in \Lcal_{L_A}$ and $B \in \R^{n \times m}$ is arbitrary. For $H \ge 1$, let $P_H := P_1^{(H)}$ be the cost-to-go matrix at step $1$ of the horizon-$H$ problem, so that $P_1 = \bar{s} I$ and $P_{H+1} = I + \mathcal{T}(P_H)$, where
\begin{equation*}
    z^\top \mathcal{T}(P) z := \min_{v \in \R^m} \|v\|^2 + (A z + B v)^\top P (A z + B v).
\end{equation*}

\begin{lemma}[Horizon Monotonicity]
    \label{lem:horizon_mono}
    Let $\bar{s} \in [0, 1]$. For all $H \ge 1$, $\bar{s} I \preceq P_H \preceq c_H I$ (with $P_H \succeq I$ for $H \ge 2$) and $P_H \preceq P_{H+1}$. Moreover, whenever $H \ge 1$ with $\bar{s} > 0$ (or $H \ge 2$ with $\bar{s} = 0$), $P_{H+1} \preceq (c_{H+1}/c_H) P_H$. Hence $P_N \preceq P_M \preceq (c_M / c_N) P_N$ for $N \le M$ (with $P_N \succ 0$ whenever $\bar{s} > 0$ or $N \ge 2$).
\end{lemma}
\begin{proof}
    The map $\mathcal{T}$ is monotone ($P \preceq P'$ implies $\mathcal{T}(P) \preceq \mathcal{T}(P')$), satisfies $0 \preceq \mathcal{T}(P) \preceq A^\top P A$ (take $v = 0$), and $\mathcal{T}(\alpha P) \preceq \alpha \mathcal{T}(P)$ for $\alpha \ge 1$ (evaluate the objective of $\mathcal{T}(\alpha P)$ at the minimizer $v$ of $\mathcal{T}(P)$ and use $\|v\|^2 \le \alpha \|v\|^2$). Hence $P_1 = \bar{s} I = c_1 I$, $P_H \succeq I$ for $H \ge 2$, $P_{H+1} \preceq I + L_A^2 c_H I = c_{H+1} I$ by induction, and $P_2 = I + \mathcal{T}(\bar{s} I) \succeq I \succeq \bar{s} I = P_1$ gives $P_H \preceq P_{H+1}$ by monotonicity~\cite{bitmead1985monotonicity, anderson1990optimal} (see also~\cite{bougerol1993kalman} for Riccati contraction); the new bound needed below is the ratio inequality $P_{H+1} \preceq (c_{H+1}/c_H) P_H$. Let $\gamma_H := c_{H+1}/c_H \ge 1$. Using $c_{H+1} = 1 + L_A^2 c_H$ and $c_{H+2} = 1 + L_A^2 c_{H+1}$, we obtain $c_{H+1}^2 - c_H c_{H+2} = c_{H+1} - c_H = (1 - \bar{s}) L_A^{2(H-1)} + \bar{s} L_A^{2H} \ge 0$, so $\gamma_H - \gamma_{H+1} = (c_{H+1} - c_H)/(c_H c_{H+1}) \ge 0$ and $(\gamma_H - \gamma_{H+1}) c_{H+1} = \gamma_H - 1$. At the base step, $P_2 \preceq c_2 I = \gamma_1 P_1$ if $\bar{s} > 0$ (and $P_3 \preceq c_3 I = \gamma_2 P_2$ if $\bar{s} = 0$, since $P_2 = I = c_2 I$). If $P_{H+1} \preceq \gamma_H P_H$, then
    \begin{align*}
        P_{H+2} & \preceq I + \mathcal{T}(\gamma_H P_H) \preceq I + \gamma_H (P_{H+1} - I)      \\
                & = \gamma_{H+1} P_{H+1} + (\gamma_H - \gamma_{H+1}) P_{H+1} - (\gamma_H - 1) I \\
                & \preceq \gamma_{H+1} P_{H+1},
    \end{align*}
    using $P_{H+1} \preceq c_{H+1} I$. The product $\gamma_N \cdots \gamma_{M-1}$ telescopes to $c_M / c_N$.
\end{proof}

\begin{proof}[Proof of the upper bound in Theorem~\ref{thm:horizon}]
    Since $M > N$ and $L_A > 0$, we have $\kappa := c_M / c_N > 1$ (with $P_N \succ 0$). Let $y := A x_0$ ($\|y\| \le L_A$). By the push-through identity~\cite{henderson1981deriving}, $u_0^{(H)} = -(I + B^\top P_H B)^{-1} B^\top P_H y = -B^\top (P_H^{-1} + B B^\top)^{-1} y$. Set $C := P_N^{1/2} B$, $w := P_N^{1/2} y$, $\Sigma := C C^\top$, and $Y := P_N^{1/2} P_M^{-1} P_N^{1/2}$. By Lemma~\ref{lem:horizon_mono}, $\kappa^{-1} I \preceq Y \preceq I$ and $\|w\|^2 = y^\top P_N y \le c_N L_A^2$. Then $u_0^{(N)} = -C^\top (I + \Sigma)^{-1} w$ and $u_0^{(M)} = -C^\top (Y + \Sigma)^{-1} w$.

    Let $z := (Y + \Sigma)^{-1} w$, $G := I - Y$, and $q := G z$, so that $0 \preceq G \preceq g I$ with $g := 1 - 1/\kappa$. From $(I + \Sigma) z - q = w$, we get $z = (I + \Sigma)^{-1}(w + q)$ and $d := z - (I + \Sigma)^{-1} w = (I + \Sigma)^{-1} q$. Hence $u_0^{(N)} - u_0^{(M)} = C^\top d$ and $\Phi_{\mathrm{horizon}} = d^\top \Sigma d$. Since $G$ and $g I - G$ commute and are positive semidefinite, $z^\top G (g I - G) z \ge 0$, i.e.,
    \begin{equation}
        \label{eq:horizon_sector}
        g\, q^\top (I + \Sigma)^{-1} (w + q) - \|q\|^2 \ge 0.
    \end{equation}
    In an eigenbasis of $\Sigma$ with eigenvalues $\sigma_j \ge 0$ and $r_j := 1/(1 + \sigma_j) \in (0, 1]$, $\Phi_{\mathrm{horizon}} = \sum_j r_j (1 - r_j) q_j^2$, and~\eqref{eq:horizon_sector} reads $\sum_j [g r_j q_j (w_j + q_j) - q_j^2] \ge 0$. Only $G$ does not commute with $\Sigma$, and it has disappeared.

    \emph{Certificate.} Let $\psi^2 := \max_{a \ge 0} a (\kappa - 1)^2 / ((1 + a)^2 (1 + \kappa a)^2)$, attained at the root $a^\star \in (0, 1/3)$ of $1 - (1 + \kappa) a - 3 \kappa a^2 = 0$. The substitution $a = c_N \tau$ gives $\psi^2 c_N L_A^2 = \varphi(N, M)$ (for unit weights) and $\tau^\star = a^\star / c_N < \frac{1}{3 c_N}$. Let $\lambda := 2 \kappa a^\star / ((1 + a^\star)(1 + \kappa a^\star))$ and $r^\star := 1/(1 + a^\star)$. Expanding with $\kappa = (1 - a^\star)/(a^\star (1 + 3 a^\star))$ gives, for all $r \in \R$,
    \begin{align*}
         & 4 \psi^2 \big(\lambda (1 - g r) - r (1 - r)\big) - (\lambda g r)^2                             \\
         & \qquad = \frac{(1 - a^\star)(1 - 3 a^\star)^2}{a^\star (1 + a^\star)^2} (r - r^\star)^2 \ge 0.
    \end{align*}
    Since $\psi^2 > 0$, this discriminant bound ensures that the quadratic in $(w_j, q_j)$,
    \begin{align*}
         & \psi^2 w_j^2 - r_j (1 - r_j) q_j^2 - \lambda \big(g r_j q_j (w_j + q_j) - q_j^2\big)                \\
         & \qquad = \psi^2 w_j^2 - \lambda g r_j w_j q_j + \big(\lambda (1 - g r_j) - r_j (1 - r_j)\big) q_j^2
    \end{align*}
    is nonnegative for every $j$. Summing over $j$ and using~\eqref{eq:horizon_sector} gives $\Phi_{\mathrm{horizon}} \le \psi^2 \|w\|^2 \le \psi^2 c_N L_A^2 = \varphi(N, M)$ (multiplying by $q/r$ restores general isotropic weights).
\end{proof}

\bibliographystyle{IEEEtran}
\bibliography{references}

@book{anderson1990optimal,
  author    = {Anderson, Brian D. O. and Moore, John B.},
  title     = {Optimal Control: Linear Quadratic Methods},
  publisher = {Prentice-Hall},
  address   = {Englewood Cliffs, NJ, USA},
  year      = {1990},
  isbn      = {0-13-638560-8}
}

@book{bertsekas2017dynamic,
  author    = {Bertsekas, Dimitri P.},
  title     = {Dynamic Programming and Optimal Control},
  edition   = {4th},
  publisher = {Athena Scientific},
  address   = {Belmont, MA, USA},
  year      = {2017},
  isbn      = {978-1-886529-43-4}
}

@article{drori2014performance,
  author  = {Drori, Yoel and Teboulle, Marc},
  title   = {Performance of first-order methods for smooth convex minimization: A novel approach},
  journal = {Math. Program.},
  volume  = {145},
  number  = {1--2},
  pages   = {451--482},
  year    = {2014},
  doi     = {10.1007/s10107-013-0653-0}
}

@article{taylor2017smooth,
  author  = {Taylor, Adrien B. and Hendrickx, Julien M. and Glineur, Fran{\c c}ois},
  title   = {Smooth strongly convex interpolation and exact worst-case performance of first-order methods},
  journal = {Math. Program.},
  volume  = {161},
  number  = {1--2},
  pages   = {307--345},
  year    = {2017},
  doi     = {10.1007/s10107-016-1009-3}
}

@article{bousselmi2024interpolation,
  author  = {Bousselmi, Nizar and Hendrickx, Julien M. and Glineur, Fran{\c c}ois},
  title   = {Interpolation conditions for linear operators and applications to performance estimation problems},
  journal = {SIAM J. Optim.},
  volume  = {34},
  number  = {3},
  pages   = {3033--3063},
  year    = {2024},
  doi     = {10.1137/23M1575391}
}

@misc{bousselmi2025convex,
  author        = {Bousselmi, Nizar and Deng, Zhicheng and Lu, Jie and Glineur, Fran{\c c}ois and Hendrickx, Julien M.},
  title         = {On the convex interpolation for linear operators},
  howpublished  = {arXiv preprint arXiv:2511.16360},
  eprint        = {2511.16360},
  archiveprefix = {arXiv},
  year          = {2025},
  doi           = {10.48550/arXiv.2511.16360}
}

@misc{couthures2026worst,
  author        = {Couthures, Anthony and Bianchin, Gianluca and Hendrickx, Julien M.},
  title         = {Worst-case finite-horizon analysis of perturbed {LQR} via the performance estimation problem},
  howpublished  = {arXiv preprint arXiv:2610.29910},
  eprint        = {2610.29910},
  archiveprefix = {arXiv},
  year          = {2026},
  doi           = {10.48550/arXiv.2610.29910}
}

@article{whidborne2007minimization,
  author  = {Whidborne, James F. and McKernan, John},
  title   = {On the minimization of maximum transient energy growth},
  journal = {IEEE Trans. Autom. Control},
  volume  = {52},
  number  = {9},
  pages   = {1762--1767},
  year    = {2007},
  doi     = {10.1109/TAC.2007.900854}
}

@article{francis1978bounded,
  author  = {Francis, Bruce A. and Glover, Keith},
  title   = {Bounded peaking in the optimal linear regulator with cheap control},
  journal = {IEEE Trans. Autom. Control},
  volume  = {23},
  number  = {4},
  pages   = {608--617},
  year    = {1978},
  doi     = {10.1109/TAC.1978.1101792}
}

@article{mckernan2007linear,
  author  = {McKernan, John and Whidborne, James F. and Papadakis, George},
  title   = {Linear quadratic control of plane {P}oiseuille flow---the transient behaviour},
  journal = {Int. J. Control},
  volume  = {80},
  number  = {12},
  pages   = {1912--1930},
  year    = {2007},
  doi     = {10.1080/00207170701477764}
}

@article{shi2026suboptimality,
  author  = {Shi, Shengling and Tsiamis, Anastasios and {De Schutter}, Bart},
  title   = {Suboptimality analysis of receding-horizon quadratic control with unknown linear systems and its applications in learning-based control},
  journal = {IEEE Trans. Autom. Control},
  volume  = {71},
  number  = {3},
  pages   = {1422--1437},
  year    = {2026},
  doi     = {10.1109/TAC.2025.3605539}
}

@inproceedings{vanelli2026interpolation,
  author    = {Vanelli, Martina and Monshizadeh, Nima and Hendrickx, Julien M.},
  title     = {Interpolation conditions for data consistency and prediction in noisy linear systems},
  booktitle = {Proc. Eur. Control Conf. (ECC)},
  pages     = {383--388},
  year      = {2026},
  doi       = {10.48550/arXiv.2504.08484}
}

@article{zhang2023revisiting,
  author  = {Zhang, Xiangyuan and Ba{\c s}ar, Tamer},
  title   = {Revisiting {LQR} control from the perspective of receding-horizon policy gradient},
  journal = {IEEE Control Syst. Lett.},
  volume  = {7},
  pages   = {1664--1669},
  year    = {2023},
  doi     = {10.1109/LCSYS.2023.3271594}
}

@article{hemati2018performance,
  author  = {Hemati, Maziar S. and Yao, Huaijin},
  title   = {Performance limitations of observer-based feedback for transient energy growth suppression},
  journal = {AIAA J.},
  volume  = {56},
  number  = {6},
  pages   = {2119--2123},
  year    = {2018},
  doi     = {10.2514/1.J056877}
}

@inproceedings{mohan2021volatility,
  author    = {Mohan, Avinash and Mannor, Shie and Kizilkale, Arman C.},
  title     = {On the volatility of optimal control policies of a class of linear quadratic regulators},
  booktitle = {Proc. Amer. Control Conf. (ACC)},
  pages     = {4533--4540},
  year      = {2021},
  doi       = {10.23919/ACC50511.2021.9482645}
}

@inproceedings{jongeneel2019robust,
  author    = {Jongeneel, Wouter and Summers, Tyler H. and {Mohajerin Esfahani}, Peyman},
  title     = {Robust linear quadratic regulator: Exact tractable reformulation},
  booktitle = {Proc. IEEE Conf. Decis. Control (CDC)},
  pages     = {6742--6747},
  year      = {2019},
  doi       = {10.1109/CDC40024.2019.9028884}
}

@article{polik2007survey,
  author  = {P{\'o}lik, Imre and Terlaky, Tam{\'a}s},
  title   = {A survey of the {S}-lemma},
  journal = {SIAM Rev.},
  volume  = {49},
  number  = {3},
  pages   = {371--418},
  year    = {2007},
  doi     = {10.1137/S003614450444614X}
}

@article{henderson1981deriving,
  author  = {Henderson, Harold V. and Searle, Shayle R.},
  title   = {On deriving the inverse of a sum of matrices},
  journal = {SIAM Rev.},
  volume  = {23},
  number  = {1},
  pages   = {53--60},
  year    = {1981},
  doi     = {10.1137/1023004}
}

@article{diamond2016cvxpy,
  author  = {Diamond, Steven and Boyd, Stephen},
  title   = {{CVXPY}: A {P}ython-embedded modeling language for convex optimization},
  journal = {J. Mach. Learn. Res.},
  volume  = {17},
  number  = {83},
  pages   = {1--5},
  year    = {2016}
}

@manual{mosek2026,
  author = {{MOSEK ApS}},
  title  = {{MOSEK} Optimizer {API} for {P}ython, Version 11.2},
  year   = {2026},
  url    = {https://docs.mosek.com/latest/pythonapi/index.html}
}

@inproceedings{fazel2001rank,
  author    = {Fazel, Maryam and Hindi, Haitham A. and Boyd, Stephen P.},
  title     = {A rank minimization heuristic with application to minimum order system approximation},
  booktitle = {Proc. Amer. Control Conf. (ACC)},
  volume    = {6},
  pages     = {4734--4739},
  year      = {2001},
  doi       = {10.1109/ACC.2001.945730}
}

@article{vandenberghe1996semidefinite,
  author  = {Vandenberghe, Lieven and Boyd, Stephen},
  title   = {Semidefinite programming},
  journal = {SIAM Rev.},
  volume  = {38},
  number  = {1},
  pages   = {49--95},
  year    = {1996},
  doi     = {10.1137/1038003}
}

@article{mayne2000constrained,
  author  = {Mayne, David Q. and Rawlings, James B. and Rao, Christopher V. and Scokaert, Pierre O. M.},
  title   = {Constrained model predictive control: Stability and optimality},
  journal = {Automatica},
  volume  = {36},
  number  = {6},
  pages   = {789--814},
  year    = {2000},
  doi     = {10.1016/S0005-1098(99)00214-9}
}

@book{rawlings2017model,
  author    = {Rawlings, James B. and Mayne, David Q. and Diehl, Moritz M.},
  title     = {Model Predictive Control: Theory, Computation, and Design},
  edition   = {2nd},
  publisher = {Nob Hill Publishing},
  address   = {Madison, WI, USA},
  year      = {2017},
  isbn      = {978-0-9759377-8-5}
}

@article{wang2010fast,
  author  = {Wang, Yang and Boyd, Stephen},
  title   = {Fast model predictive control using online optimization},
  journal = {IEEE Trans. Control Syst. Technol.},
  volume  = {18},
  number  = {2},
  pages   = {267--278},
  year    = {2010},
  doi     = {10.1109/TCST.2009.2017934}
}

@article{alhajeri2020tuning,
  author  = {Alhajeri, Mohammed and Soroush, Masoud},
  title   = {Tuning guidelines for model-predictive control},
  journal = {Ind. Eng. Chem. Res.},
  volume  = {59},
  number  = {10},
  pages   = {4177--4191},
  year    = {2020},
  doi     = {10.1021/acs.iecr.9b05931}
}

@inproceedings{marco2016automatic,
  author    = {Marco, Alonso and Hennig, Philipp and Bohg, Jeannette and Schaal, Stefan and Trimpe, Sebastian},
  title     = {Automatic {LQR} tuning based on {G}aussian process global optimization},
  booktitle = {Proc. IEEE Int. Conf. Robot. Autom. (ICRA)},
  pages     = {270--277},
  year      = {2016},
  doi       = {10.1109/ICRA.2016.7487144}
}

@article{bitmead1985monotonicity,
  author  = {Bitmead, Robert R. and Gevers, Michel R. and Petersen, Ian R. and Kaye, R. John},
  title   = {Monotonicity and stabilizability properties of solutions of the {R}iccati difference equation: Propositions, lemmas, theorems, fallacious conjectures and counterexamples},
  journal = {Syst. Control Lett.},
  volume  = {5},
  number  = {5},
  pages   = {309--315},
  year    = {1985},
  doi     = {10.1016/0167-6911(85)90027-1}
}

@article{kim2016optimized,
  author  = {Kim, Donghwan and Fessler, Jeffrey A.},
  title   = {Optimized first-order methods for smooth convex minimization},
  journal = {Math. Program.},
  volume  = {159},
  number  = {1--2},
  pages   = {81--107},
  month   = sep,
  year    = {2016},
  doi     = {10.1007/s10107-015-0949-3}
}

@article{goujaud2025provable,
  author  = {Goujaud, Baptiste and Taylor, Adrien B. and Dieuleveut, Aymeric},
  title   = {Provable non-accelerations of the heavy-ball method},
  journal = {Math. Program.},
  note    = {early access},
  year    = {2025},
  doi     = {10.1007/s10107-025-02269-2}
}

@article{grimmer2024provably,
  author  = {Grimmer, Benjamin},
  title   = {Provably faster gradient descent via long steps},
  journal = {SIAM J. Optim.},
  volume  = {34},
  number  = {3},
  pages   = {2588--2608},
  year    = {2024},
  doi     = {10.1137/23M1588408}
}

@article{colla2023automatic,
  author  = {Colla, S{\'e}bastien and Hendrickx, Julien M.},
  title   = {Automatic performance estimation for decentralized optimization},
  journal = {IEEE Trans. Autom. Control},
  volume  = {68},
  number  = {12},
  pages   = {7136--7150},
  year    = {2023},
  doi     = {10.1109/TAC.2023.3251902}
}

@article{lessard2016analysis,
  author  = {Lessard, Laurent and Recht, Benjamin and Packard, Andrew},
  title   = {Analysis and design of optimization algorithms via integral quadratic constraints},
  journal = {SIAM J. Optim.},
  volume  = {26},
  number  = {1},
  pages   = {57--95},
  year    = {2016},
  doi     = {10.1137/15M1009597}
}

@article{dasgupta2024branch,
  author  = {{Das Gupta}, Shuvomoy and {Van Parys}, Bart P. G. and Ryu, Ernest K.},
  title   = {Branch-and-bound performance estimation programming: A unified methodology for constructing optimal optimization methods},
  journal = {Math. Program.},
  volume  = {204},
  number  = {1--2},
  pages   = {567--639},
  year    = {2024},
  doi     = {10.1007/s10107-023-01973-1}
}

@article{sussmann1991peaking,
  author  = {Sussmann, H{\'e}ctor J. and Kokotovi{\'c}, Petar V.},
  title   = {The peaking phenomenon and the global stabilization of nonlinear systems},
  journal = {IEEE Trans. Autom. Control},
  volume  = {36},
  number  = {4},
  pages   = {424--440},
  year    = {1991},
  doi     = {10.1109/9.75101}
}

@article{polyak2016large,
  author  = {Polyak, Boris T. and Smirnov, Georgi V.},
  title   = {Large deviations for non-zero initial conditions in linear systems},
  journal = {Automatica},
  volume  = {74},
  pages   = {297--307},
  year    = {2016},
  doi     = {10.1016/j.automatica.2016.07.047}
}

@book{bryson1975applied,
  author    = {Bryson, Jr., Arthur E. and Ho, Yu-Chi},
  title     = {Applied Optimal Control: Optimization, Estimation, and Control},
  publisher = {Hemisphere},
  address   = {Washington, DC, USA},
  year      = {1975},
  isbn      = {978-0-89116-228-5}
}

@article{zafiriou1985digital,
  author  = {Zafiriou, Evanghelos and Morari, Manfred},
  title   = {Digital controllers for {SISO} systems: A review and a new algorithm},
  journal = {Int. J. Control},
  volume  = {42},
  number  = {4},
  pages   = {855--876},
  year    = {1985},
  doi     = {10.1080/00207178508933400}
}

@article{grune2008infinite,
  author  = {Gr{\"u}ne, Lars and Rantzer, Anders},
  title   = {On the infinite horizon performance of receding horizon controllers},
  journal = {IEEE Trans. Autom. Control},
  volume  = {53},
  number  = {9},
  pages   = {2100--2111},
  year    = {2008},
  doi     = {10.1109/TAC.2008.927799}
}

@article{na2020exponential,
  author  = {Na, Sen and Anitescu, Mihai},
  title   = {Exponential decay in the sensitivity analysis of nonlinear dynamic programming},
  journal = {SIAM J. Optim.},
  volume  = {30},
  number  = {2},
  pages   = {1527--1554},
  year    = {2020},
  doi     = {10.1137/19M1265065}
}

@article{grune2018turnpike,
  author  = {Gr{\"u}ne, Lars and Guglielmi, Roberto},
  title   = {Turnpike properties and strict dissipativity for discrete time linear quadratic optimal control problems},
  journal = {SIAM J. Control Optim.},
  volume  = {56},
  number  = {2},
  pages   = {1282--1302},
  year    = {2018},
  doi     = {10.1137/17M112350X}
}

@article{mayne2005robust,
  author  = {Mayne, David Q. and Seron, Maria M. and Rakovi{\'c}, Sa{\v s}a V.},
  title   = {Robust model predictive control of constrained linear systems with bounded disturbances},
  journal = {Automatica},
  volume  = {41},
  number  = {2},
  pages   = {219--224},
  year    = {2005},
  doi     = {10.1016/j.automatica.2004.08.019}
}

@article{bougerol1993kalman,
  author  = {Bougerol, Philippe},
  title   = {Kalman filtering with random coefficients and contractions},
  journal = {SIAM J. Control Optim.},
  volume  = {31},
  number  = {4},
  pages   = {942--959},
  year    = {1993},
  doi     = {10.1137/0331041}
}

@misc{couthures2026code,
  author       = {Couthures, Anthony and Bianchin, Gianluca and Hendrickx, Julien M.},
  title        = {{KKT-PEP}: Performance Estimation Reveals Worst-Case Limitations of Finite-Horizon {LQR} (companion code)},
  howpublished = {Zenodo},
  year         = {2026},
  url          = {https://doi.org/10.5281/zenodo.25209101}
}

@article{durand2016economic,
  author  = {Durand, Helen and Ellis, Matthew
             and Christofides, Panagiotis D.},
  title   = {Economic model predictive control designs
             for input rate-of-change constraint handling
             and guaranteed economic performance},
  journal = {Computers \& Chemical Engineering},
  volume  = {92},
  pages   = {18--36},
  year    = {2016},
  doi     = {10.1016/j.compchemeng.2016.04.026}
}

@article{wonham1968separation,
  author  = {Wonham, W. M.},
  title   = {On the Separation Theorem of Stochastic Control},
  journal = {SIAM Journal on Control},
  volume  = {6},
  number  = {2},
  pages   = {312--326},
  year    = {1968},
  doi     = {10.1137/0306023}
}

\begin{IEEEbiography}[{\includegraphics[width=1in,height=1.25in,clip,keepaspectratio]{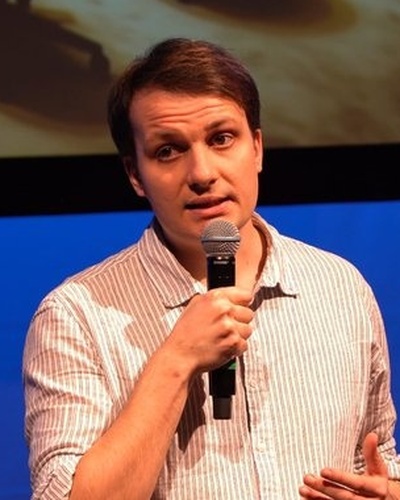}}]{Anthony Couthures}
    received the B.Sc.\ degree in fundamental mathematics from the University of Bordeaux, Bordeaux, France, in 2017, the M.Sc.\ degrees in mathematics and applications from the University of Paris-Saclay, Orsay, France, in 2021 (analysis, modeling, and simulation) and 2022 (optimization and game theory), and the Ph.D.\ degree from the Research Center for Automatic Control of Nancy (CRAN), CNRS and University of Lorraine, Nancy, France, in 2026. He is currently a Postdoctoral Researcher with the ICTEAM Institute, UCLouvain, Louvain-la-Neuve, Belgium. His research interests include coupled opinion and environmental dynamics, game theory, dynamical systems, convex optimization, and multi-agent systems.
\end{IEEEbiography}

\begin{IEEEbiography}[{\includegraphics[width=1in,height=1.25in,clip,keepaspectratio]{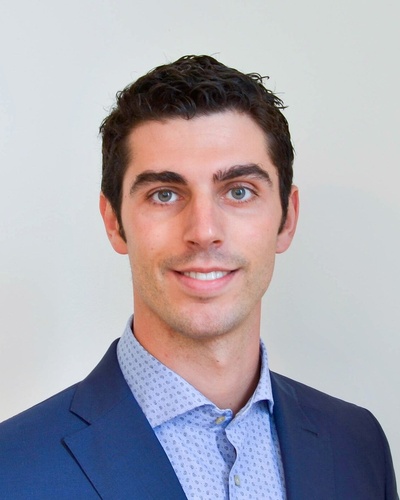}}]{Gianluca Bianchin}
    (S'15, M'20) received the Ph.D.\ degree in Mechanical Engineering at the University of California Riverside, USA, in 2020, and the Laurea Magistrale degree in Controls Engineering at the University of Padua, Italy, in 2014. He is currently an Assistant Professor in the ICTEAM Institute at the University of Louvain, Belgium, and an Investigator of the WEL Research Institute, Belgium. Previously, he was a Postdoctoral Scholar in the ECEE Department at the University of Colorado Boulder. He has also held visiting positions at the KTH Royal Institute of Technology, at the Bosch Research and Technology Center North America, and at the Pacific Northwest National Laboratory. His research interests include dynamical systems, control theory, and algorithmic optimization and their applications in network infrastructures.
\end{IEEEbiography}

\begin{IEEEbiography}[{\includegraphics[width=1in,height=1.25in,clip,keepaspectratio]{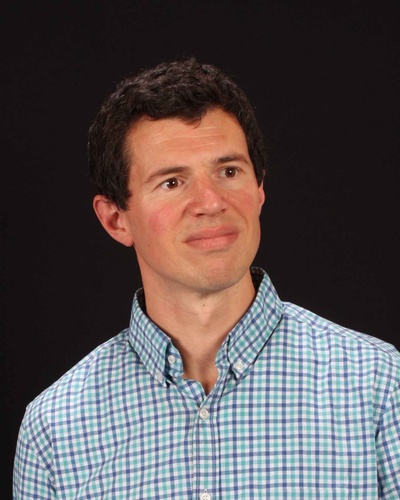}}]{Julien M. Hendrickx}
    is professor of mathematical engineering at UCLouvain, in the Ecole Polytechnique de Louvain since 2010, and is currently the head of the ICTEAM institute.

    He obtained an engineering degree in applied mathematics (2004) and a PhD in mathematical engineering (2008) from the same university. He has been a visiting researcher at the University of Illinois at Urbana Champaign in 2003--2004, at the National ICT Australia in 2005 and 2006, and at the Massachusetts Institute of Technology in 2006 and 2008. He was a postdoctoral fellow at the Laboratory for Information and Decision Systems of the Massachusetts Institute of Technology in 2009 and 2010, holding postdoctoral fellowships of the F.R.S.-FNRS (Fund for Scientific Research) and of Belgian American Education Foundation. He was also resident scholar at the Center for Information and Systems Engineering (Boston University) in 2018--2019, holding a WBI.World excellence fellowship.

    Doctor Hendrickx is the recipient of the 2008 EECI award for the best PhD thesis in Europe in the field of Embedded and Networked Control, and of the Alcatel-Lucent-Bell 2009 award for a PhD thesis on original new concepts or application in the domain of information or communication technologies.
\end{IEEEbiography}

\end{document}